\documentclass[11pt]{amsart}

\usepackage{amsmath,amssymb,amsthm,mathtools}
\numberwithin{equation}{section}
\usepackage{enumitem}
\usepackage{hyperref}
\usepackage[margin=1.15in]{geometry}

\newtheorem{theorem}{Theorem}[section]
\newtheorem{lemma}[theorem]{Lemma}

\newtheorem{corollary}[theorem]{Corollary}

\title[The Maurey--Pisier problem for BMW type]
{The Maurey--Pisier problem for Bourgain--Milman--Wolfson type}

\author{Nika Areshidze}
\address{
Department of Mathematics,
University of California, Irvine,
Irvine, CA 92697, USA
}
\email{nareshid@uci.edu}

\author{Paata Ivanisvili}
\address{
Department of Mathematics,
University of California, Irvine,
Irvine, CA 92697, USA
}
\email{pivanisv@uci.edu}



\begin{document}

\begin{abstract}
In this paper we settle the Maurey--Pisier problem for
Bourgain--Milman--Wolfson (BMW) type in the negative.
For every $1<p<2$, we construct a complete separable metric
space $M_{p}$ with supremal BMW type exponent $p_{M_{p}}=p$ such that
the least distortion of the cubes $(\{0,1\}^{n},\|\cdot\|_{p})$
in $M_{p}$ tends to infinity as $n\to\infty$.

Nevertheless, we show that for every $n\ge 1$ and every
$\epsilon>0$, the cube $(\{0,1\}^{n},\|\cdot\|_{p})$
admits a bi-Lipschitz embedding into a finite $\ell_{2}$
product of $M_{p}$ with distortion at most $1+\epsilon$.
This gives a negative answer to a question of Naor for
every $1<p<2$.

We also characterize the metric spaces into which the discrete
$\ell_{p}$ cubes embed with uniformly bounded distortion.
More precisely, for every metric space $M$ and every $1<p<2$,
the least uniform distortion of these cubes in $M$ equals the
infimum of $\mathrm{BMW}_{p}(Y)$ over all subsets $Y\subseteq M$
with $p_{Y}=p$.

Furthermore, we prove that BMW type $p$ implies Enflo type $q$
for every $1<q<p$ and that the supremal BMW and Enflo type
exponents coincide for every metric space. For Banach spaces,
we show that BMW type $p$ is equivalent to equal-norm type $p$.
In particular, for every $1<p<2$, there exists a Banach space
$X$ with $p_{X}=p$ which has BMW type $p$ but does not have
Enflo type $p$.
\end{abstract}
 
\maketitle

\section{Introduction}\label{section 1}

Let $X$ be an infinite-dimensional Banach space and let $p_{X}$
denote the supremum of its Rademacher type exponents.
The Maurey--Pisier theorem \cite{MaureyPisier} asserts that
$X$ contains almost isometric copies of $\ell_{p_{X}}^{n}$
for every $n\ge 1$, regardless of whether the supremum
defining $p_{X}$ is attained. The cases $p_{X}=1$ and $p_{X}=2$ follow from the theorems of Pisier \cite{Pisier1973} and Dvoretzky \cite{Dvoretzky}, respectively. For $1\le p\le 2$, write $Q_{p}^{n}=(\{0,1\}^{n},\|\cdot\|_{p})$.

Let $(N,d_{N})$ and $(M,d_{M})$ be metric spaces. A map $f:N\to M$ is a bi-Lipschitz embedding with distortion at most $D\ge 1$ if there exists $s>0$ such that

$$s\,d_{N}(x,y)\le d_{M}(f(x),f(y))\le Ds\,d_{N}(x,y)$$

for every $x,y\in N$. We denote by $c_{M}(N)$ the infimum of all such $D$, with the convention that $c_{M}(N)=\infty$ if no such embedding exists.

Restricting the embeddings given by the Maurey--Pisier theorem to $\{0,1\}^{n}$ gives

$$c_{X}(Q_{p_{X}}^{n})=1\qquad\text{for every }n\ge 1.$$

Bourgain, Milman and Wolfson \cite{BMW} introduced a notion of type for metric spaces, now called BMW type, and asked whether the preceding conclusion admits a metric analogue. For Banach spaces they proved that the supremal BMW type exponent agrees with the supremal Rademacher type exponent.

Recall that a metric space $(M,d_{M})$ has BMW type $p$, where $1\le p\le 2$, if there exists $B<\infty$ such that for every $n\ge 1$ and every map $f:\{0,1\}^{n}\to M$,

$$\mathbb{E}_{\varepsilon}d_{M}(f(\varepsilon),f(\overline{\varepsilon}))^{2}
\le B^{2}n^{2/p-1}\sum_{i=1}^{n}\mathbb{E}_{\varepsilon}d_{M}(f(\varepsilon),f(\varepsilon^{(i)}))^{2}.$$

Here $\varepsilon$ is uniformly distributed on $\{0,1\}^{n}$, $\overline{\varepsilon}$ is the vertex opposite to $\varepsilon$ and $\varepsilon^{(i)}$ is obtained from $\varepsilon$ by flipping its $i$-th coordinate. We denote the least admissible constant by $\mathrm{BMW}_{p}(M)$, with value $\infty$ if no finite constant exists, and put

$$p_{M}=\sup\{p\in[1,2]:\mathrm{BMW}_{p}(M)<\infty\}.$$

We say that $M$ attains its BMW type exponent if $\mathrm{BMW}_{p_{M}}(M)<\infty$.

Bourgain, Milman and Wolfson \cite{BMW} proved that if $p_{M}=1$, then $c_{M}(Q_{1}^{n})=1$ for every $n\ge 1$. At the other endpoint, the real line already gives a counterexample. Indeed, $p_{\mathbb{R}}=2$, whereas $c_{\mathbb{R}}(Q_{2}^{n})\to\infty$ as $n\to\infty$ (see \cite[Section~1.3.2]{NaorSpectral}). The remaining question is whether every metric space $M$ with $1<p_{M}<2$ satisfies

$$\sup_{n\ge 1}c_{M}(Q_{p_{M}}^{n})<\infty.$$

We give a negative answer. For every $1<p<2$, we construct in Section~\ref{section 3} a complete separable metric space $M_{p}=(\ell_{1},d_{p})$ such that

$$p_{M_{p}}=p,\qquad \mathrm{BMW}_{p}(M_{p})=\infty,\qquad
\lim_{n\to\infty}c_{M_{p}}(Q_{p}^{n})=\infty.$$

In fact, the distortion already tends to infinity on a single path in each cube (Theorem~\ref{theorem 3.5}). Its vertices are obtained by changing the coordinates from zero to one in order, so the distance between the $i$-th and $j$-th vertices is $|i-j|^{1/p}$.

If $1<p_{M}<2$ and $M$ attains its BMW type exponent, Theorem~\ref{theorem 4.4} gives

$$\sup_{n\ge 1}c_{M}(Q_{p_{M}}^{n})\le\mathrm{BMW}_{p_{M}}(M).$$

More generally, for every metric space $M$ and every $1<p<2$, we prove in Theorem~\ref{theorem 4.9} that

$$\sup_{n\ge 1}c_{M}(Q_{p}^{n})
=\inf_{\substack{Y\subseteq M\\p_{Y}=p}}\mathrm{BMW}_{p}(Y),$$

where $\inf\varnothing=\infty$. If the supremum is finite, the infimum is attained by a countable subset $Y$, closed in $M$ and having at most one accumulation point. In particular, for $1<p_{M}<2$, the metric Maurey--Pisier problem has an affirmative answer for $M$ if and only if some $Y\subseteq M$ satisfies $p_{Y}=p_{M}$ and $\mathrm{BMW}_{p_{Y}}(Y)<\infty$.

Naor \cite[Theorem~1.15]{NaorSpectral} proved that if $M$ has at least two points and attains its BMW type exponent, then the cubes $Q_{p_{M}}^{n}$ embed with uniformly bounded distortion into finite $\ell_{2}$ products of $M$. He also asked the following question \cite[Section~1.3.2]{NaorSpectral}. If $1<p<2$ and the cubes $Q_{p}^{n}$ embed with uniformly bounded distortion into finite $\ell_{2}$ products of $M$, must they embed with uniformly bounded distortion into $M$ itself? The number of factors is allowed to depend on $n$.

The same spaces $M_{p}$ give a negative answer for every $1<p<2$. Indeed, we prove in Theorem~\ref{theorem 5.1} that

$$\inf_{N\ge 1}c_{\ell_{2}^{N}(M_{p})}(Q_{p}^{n})=1\qquad\text{for every }n\ge 1.$$

Both results rely on the form of the metric $d_{p}(x,y)=\varphi_{p}(\|x-y\|_{1})$. The oscillations of $\varphi_{p}(t)/t^{1/p}$ prevent the paths in Theorem~\ref{theorem 3.5} from embedding into $M_{p}$ with uniformly bounded distortion. In the product we average out these oscillations by taking different dilations of the cube in different coordinates.

For Banach spaces, we determine the linear property corresponding to BMW type at each fixed exponent. Let $1\le p\le 2$ and let $(\delta_{i})_{i\ge 1}$ be a sequence of independent uniform signs. Recall that a Banach space $X$ has Rademacher type $p$ if there exists $T<\infty$ such that for every $n\ge 1$ and every $x_{1},\ldots,x_{n}\in X$,

$$\left(\mathbb{E}_{\delta}\left\|\sum_{i=1}^{n}\delta_{i}x_{i}\right\|_{X}^{p}\right)^{1/p}
\le T\left(\sum_{i=1}^{n}\|x_{i}\|_{X}^{p}\right)^{1/p}.$$

We say that $X$ has equal-norm type $p$ if there exists $C<\infty$ such that for every $n\ge 1$ and every $x_{1},\ldots,x_{n}\in X$,

$$\left(\mathbb{E}_{\delta}\left\|\sum_{i=1}^{n}\delta_{i}x_{i}\right\|_{X}^{2}\right)^{1/2}
\le Cn^{1/p}\max_{1\le i\le n}\|x_{i}\|_{X}.$$

Equivalently, the Rademacher type $p$ inequality is required only for vectors of equal norm (see \cite{HeinrichHinrichs}).

In Theorem~\ref{theorem 2.5} we prove that for every Banach space $X$ and every $1\le p\le 2$,

$$X\text{ has BMW type }p\quad\Longleftrightarrow\quad X\text{ has equal-norm type }p.$$

We also compare BMW type with Enflo type, which arose from Enflo's work on uniform homeomorphisms \cite{Enflo}. A metric space $(M,d_{M})$ has Enflo type $p$, where $1\le p\le 2$, if there exists $A<\infty$ such that for every $n\ge 1$ and every map $f:\{0,1\}^{n}\to M$,

$$\mathbb{E}_{\varepsilon}d_{M}(f(\varepsilon),f(\overline{\varepsilon}))^{p}
\le A^{p}\sum_{i=1}^{n}\mathbb{E}_{\varepsilon}d_{M}(f(\varepsilon),f(\varepsilon^{(i)}))^{p}.$$

We denote the least admissible constant by $E_{p}(M)$, with the same convention as above. In Theorems~\ref{theorem 2.2} and~\ref{theorem 2.3} we show that Enflo type $p$ implies BMW type $p$, with

$$\mathrm{BMW}_{p}(M)\le\sqrt{E_{p}(M)^{2}+1},$$

and that BMW type $p$ implies Enflo type $q$ for every $1<q<p$. Consequently, for every metric space $M$,

$$p_{M}=\sup\{p\in[1,2]:E_{p}(M)<\infty\}.$$

For Banach spaces, Pisier \cite{Pisier} proved that Rademacher type $p$ implies Enflo type $q$ for every $1<q<p$. Ivanisvili, van Handel and Volberg \cite{IVV} settled Enflo's question by showing that Rademacher type $p$ and Enflo type $p$ coincide.

Tzafriri \cite{Tzafriri} constructed, for every $1<p<2$, a Banach space with equal-norm type $p$ which does not have Rademacher type $p$. By Theorem~\ref{theorem 2.5} and the result of Ivanisvili, van Handel and Volberg, this space has BMW type $p$ and fails to have Enflo type $p$. Thus the restriction $q<p$ is sharp for every $1<p<2$, even for Banach spaces. At $p=2$ the two metric inequalities coincide.

\section{BMW type and Enflo type}\label{section 2}

In this section we show that the supremal BMW and Enflo type exponents coincide for every metric space. We also show that the two notions of type may differ at the endpoint, even for Banach spaces.

Let $\{0,1\}^{n}$ be equipped with the uniform probability measure. For a function $f:\{0,1\}^{n}\to\mathbb{R}$, write

$$\mathbb{E}f=\frac{1}{2^{n}}\sum_{\varepsilon\in\{0,1\}^{n}}f(\varepsilon),$$

and, for $1\le p<\infty$, $\|f\|_{p}=(\mathbb{E}|f|^{p})^{1/p}$. Set

$$D_{i}f(\varepsilon)=\frac{f(\varepsilon)-f(\varepsilon^{(i)})}{2},$$

where $\varepsilon^{(i)}$ is obtained from $\varepsilon$ by flipping its $i$-th coordinate.

We will use the following standard Poincar\'{e}-type inequality on the discrete cube. For every $1\le q\le 2$ and every function $f:\{0,1\}^{n}\to\mathbb{R}$,
\begin{equation}\label{equation 2.1}
\|f-\mathbb{E}f\|_{q}^{q}\le\sum_{i=1}^{n}\|D_{i}f\|_{q}^{q}.
\end{equation}

Let $(M,d_{M})$ be a metric space and $f:\{0,1\}^{n}\to M$. For $A\subseteq[n]:=\{1,2,\ldots,n\}$, let $\varepsilon^{A}$ denote the point obtained from $\varepsilon$ by flipping the coordinates in $A$.

\begin{lemma}\label{lemma 2.1}
Let $(M,d_{M})$ be a metric space, $1\le q\le 2$, and $f:\{0,1\}^{n}\to M$. For every $A\subseteq[n]$, we have

$$\left\|d_{M}(f(\varepsilon),f(\varepsilon^{A}))-\mathbb{E}_{\varepsilon}d_{M}(f(\varepsilon),f(\varepsilon^{A}))\right\|_{q}^{q}
\le\sum_{i=1}^{n}\left\|d_{M}(f(\varepsilon),f(\varepsilon^{(i)}))\right\|_{q}^{q}.$$
\end{lemma}

\begin{proof}
Apply inequality~\eqref{equation 2.1} to the function $\varepsilon\mapsto d_{M}(f(\varepsilon),f(\varepsilon^{A}))$. This gives

$$\left\|d_{M}(f(\varepsilon),f(\varepsilon^{A}))-\mathbb{E}_{\varepsilon}d_{M}(f(\varepsilon),f(\varepsilon^{A}))\right\|_{q}^{q}
\le\sum_{i=1}^{n}\left\|D_{i}d_{M}(f(\varepsilon),f(\varepsilon^{A}))\right\|_{q}^{q}.$$

Now it remains to show that, for every $1\le i\le n$,

$$\left\|D_{i}d_{M}(f(\varepsilon),f(\varepsilon^{A}))\right\|_{q}^{q}
\le\left\|d_{M}(f(\varepsilon),f(\varepsilon^{(i)}))\right\|_{q}^{q}.$$

By the reverse triangle inequality applied twice,

$$\left|d_{M}(f(\varepsilon),f(\varepsilon^{A}))-d_{M}(f(\varepsilon^{(i)}),f((\varepsilon^{A})^{(i)}))\right|
\le d_{M}(f(\varepsilon),f(\varepsilon^{(i)}))
+d_{M}(f((\varepsilon^{A})^{(i)}),f(\varepsilon^{A})).$$

Since $(\varepsilon^{A})^{(i)}=(\varepsilon^{(i)})^{A}$, applying this inequality gives

$$\begin{aligned}
|D_{i}d_{M}(f(\varepsilon),f(\varepsilon^{A}))|
&=\frac{1}{2}\left|d_{M}(f(\varepsilon),f(\varepsilon^{A}))-d_{M}(f(\varepsilon^{(i)}),f((\varepsilon^{A})^{(i)}))\right|\\
&\le\frac{1}{2}\left[d_{M}(f(\varepsilon),f(\varepsilon^{(i)}))
+d_{M}(f((\varepsilon^{(i)})^{A}),f(\varepsilon^{A}))\right].
\end{aligned}$$

Taking the $L^{q}$ norm of both sides and using the triangle inequality gives

$$\begin{aligned}
\|D_{i}d_{M}(f(\varepsilon),f(\varepsilon^{A}))\|_{q}
&\le\frac{1}{2}\|d_{M}(f(\varepsilon),f(\varepsilon^{(i)}))\|_{q}
+\frac{1}{2}\|d_{M}(f((\varepsilon^{(i)})^{A}),f(\varepsilon^{A}))\|_{q}\\
&=\|d_{M}(f(\varepsilon),f(\varepsilon^{(i)}))\|_{q}.
\end{aligned}$$

The equality follows from symmetry of $d_{M}$ and the fact that $\varepsilon\mapsto\varepsilon^{A}$ preserves the uniform measure. Raising both sides to the power $q$ proves the required inequality.
\end{proof}

Pisier \cite{Pisier} observed that Enflo type $p$ implies BMW type $q$ for every $1<q<p$. For completeness, we include a short proof that one can take $q=p$.

\begin{theorem}\label{theorem 2.2}
Let $(M,d_{M})$ be a metric space with Enflo type $p$, where $1\le p\le 2$. Then $(M,d_{M})$ has BMW type $p$ and

$$\mathrm{BMW}_{p}(M)\le\sqrt{E_{p}(M)^{2}+1}.$$
\end{theorem}

\begin{proof}
Let $f:\{0,1\}^{n}\to M$. By Lemma~\ref{lemma 2.1} with $q=2$ and $A=[n]$, we have

$$\left\|d_{M}(f(\varepsilon),f(\overline{\varepsilon}))
-\mathbb{E}_{\varepsilon}d_{M}(f(\varepsilon),f(\overline{\varepsilon}))\right\|_{2}^{2}
\le\sum_{i=1}^{n}\mathbb{E}_{\varepsilon}d_{M}(f(\varepsilon),f(\varepsilon^{(i)}))^{2}.$$

Clearly,

$$\left\|d_{M}(f(\varepsilon),f(\overline{\varepsilon}))
-\mathbb{E}_{\varepsilon}d_{M}(f(\varepsilon),f(\overline{\varepsilon}))\right\|_{2}^{2}
=\mathbb{E}_{\varepsilon}d_{M}(f(\varepsilon),f(\overline{\varepsilon}))^{2}
-\left[\mathbb{E}_{\varepsilon}d_{M}(f(\varepsilon),f(\overline{\varepsilon}))\right]^{2}.$$

For the second term, by the Enflo type inequality and H\"{o}lder's inequality,

$$\begin{aligned}
\left[\mathbb{E}_{\varepsilon}d_{M}(f(\varepsilon),f(\overline{\varepsilon}))\right]^{2}
&\le\left(\mathbb{E}_{\varepsilon}d_{M}(f(\varepsilon),f(\overline{\varepsilon}))^{p}\right)^{2/p}\\
&\le E_{p}(M)^{2}\left[\sum_{i=1}^{n}\mathbb{E}_{\varepsilon}d_{M}(f(\varepsilon),f(\varepsilon^{(i)}))^{p}\right]^{2/p}\\
&\le E_{p}(M)^{2}n^{2/p-1}
\sum_{i=1}^{n}\mathbb{E}_{\varepsilon}d_{M}(f(\varepsilon),f(\varepsilon^{(i)}))^{2}.
\end{aligned}$$

Hence, using the inequalities above,

$$\begin{aligned}
\mathbb{E}_{\varepsilon}d_{M}(f(\varepsilon),f(\overline{\varepsilon}))^{2}
&\le\left(1+E_{p}(M)^{2}n^{2/p-1}\right)
\sum_{i=1}^{n}\mathbb{E}_{\varepsilon}d_{M}(f(\varepsilon),f(\varepsilon^{(i)}))^{2}\\
&\le\left(1+E_{p}(M)^{2}\right)n^{2/p-1}
\sum_{i=1}^{n}\mathbb{E}_{\varepsilon}d_{M}(f(\varepsilon),f(\varepsilon^{(i)}))^{2},
\end{aligned}$$

where the last inequality follows from $n^{2/p-1}\ge 1$. This proves the theorem.
\end{proof}

We now prove the converse implication for every smaller exponent.

\begin{theorem}\label{theorem 2.3}
Let $(M,d_{M})$ be a metric space with BMW type $p$, where $1<p\le 2$. Then $(M,d_{M})$ has Enflo type $q$ for every $1<q<p$.
\end{theorem}

\begin{proof}
Let $B$ be a BMW type $p$ constant for $M$, and fix $1<q<p$. Choose an integer $m\ge 2$ such that

$$Bm^{1/p-1/q}\le\frac{1}{2}$$

and put $C=2+2Bm^{1/p}(1+m2^{m})$. We prove by induction on $n$ that every $f:\{0,1\}^{n}\to M$ satisfies

$$\left[\mathbb{E}_{\varepsilon}d_{M}(f(\varepsilon),f(\overline{\varepsilon}))^{q}\right]^{1/q}
\le C\left[\sum_{i=1}^{n}\mathbb{E}_{\varepsilon}d_{M}(f(\varepsilon),f(\varepsilon^{(i)}))^{q}\right]^{1/q}.$$

The case $n=1$ is immediate. Suppose the assertion holds in all dimensions smaller than $n$. If the sum on the right is zero, then $f$ is constant and the conclusion is immediate. Otherwise, by rescaling the metric, we may assume that
\begin{equation}\label{equation 2.2}
\sum_{i=1}^{n}\mathbb{E}_{\varepsilon}d_{M}(f(\varepsilon),f(\varepsilon^{(i)}))^{q}=1.
\end{equation}

We claim that there exists a partition of $[n]$ into possibly empty subsets $A_{1},\ldots,A_{m}$ such that for each nonempty $A_{j}$ there exists an index $i_{j}\in A_{j}$ with

$$\sum_{i\in A_{j}\setminus\{i_{j}\}}\mathbb{E}_{\varepsilon}d_{M}(f(\varepsilon),f(\varepsilon^{(i)}))^{q}\le\frac{1}{m}.$$

Indeed, start with $A_{1}=\cdots=A_{m}=\emptyset$ and assign the indices $1,\ldots,n$ one at a time, always choosing a set for which the sum of the quantities $\mathbb{E}_{\varepsilon}d_{M}(f(\varepsilon),f(\varepsilon^{(i)}))^{q}$ over all indices already assigned to it is smallest. After all indices have been assigned, let $i_{j}$ be the last index added to each nonempty $A_{j}$. Suppose that, for some nonempty $A_{j}$,

$$\sum_{i\in A_{j}\setminus\{i_{j}\}}\mathbb{E}_{\varepsilon}d_{M}(f(\varepsilon),f(\varepsilon^{(i)}))^{q}>\frac{1}{m}.$$

By construction, immediately before $i_{j}$ was assigned to $A_{j}$, the sum in every other set was at least as large as the sum in $A_{j}$. Thus all $m$ sums would have been greater than $1/m$, contradicting \eqref{equation 2.2}. This proves the claim.

For each $A_{j}$ with at least two elements, fix the coordinates outside $A_{j}\setminus\{i_{j}\}$ and apply the induction hypothesis to the remaining coordinates. Averaging over the fixed coordinates gives

$$\mathbb{E}_{\varepsilon}d_{M}\left(f(\varepsilon),f(\varepsilon^{A_{j}\setminus\{i_{j}\}})\right)^{q}
\le C^{q}\sum_{i\in A_{j}\setminus\{i_{j}\}}\mathbb{E}_{\varepsilon}d_{M}(f(\varepsilon),f(\varepsilon^{(i)}))^{q}
\le\frac{C^{q}}{m}.$$

If $A_{j}=\{i_{j}\}$, the preceding estimate holds trivially. By the triangle inequality,

$$d_{M}(f(\varepsilon),f(\varepsilon^{A_{j}}))
\le d_{M}(f(\varepsilon),f(\varepsilon^{A_{j}\setminus\{i_{j}\}}))
+d_{M}(f(\varepsilon^{A_{j}\setminus\{i_{j}\}}),f(\varepsilon^{A_{j}})).$$

Averaging over $\varepsilon$, using the fact that $\varepsilon\mapsto\varepsilon^{A_{j}\setminus\{i_{j}\}}$ preserves the uniform measure, and using the monotonicity of $L^{q}$ norms, we obtain

$$\begin{aligned}
\mathbb{E}_{\varepsilon}d_{M}(f(\varepsilon),f(\varepsilon^{A_{j}}))
&\le\left[\mathbb{E}_{\varepsilon}d_{M}(f(\varepsilon),f(\varepsilon^{A_{j}\setminus\{i_{j}\}}))^{q}\right]^{1/q}
+\left[\mathbb{E}_{\varepsilon}d_{M}(f(\varepsilon),f(\varepsilon^{(i_{j})}))^{q}\right]^{1/q}\\
&\le\frac{C}{m^{1/q}}+\left[\sum_{i=1}^{n}\mathbb{E}_{\varepsilon}d_{M}(f(\varepsilon),f(\varepsilon^{(i)}))^{q}\right]^{1/q}
\le\frac{C}{m^{1/q}}+1.
\end{aligned}$$

If $A_{j}=\emptyset$, then $\varepsilon^{A_{j}}=\varepsilon$, so the same estimate holds trivially. Hence, for every $1\le j\le m$,
\begin{equation}\label{equation 2.3}
\mathbb{E}_{\varepsilon}d_{M}(f(\varepsilon),f(\varepsilon^{A_{j}}))
\le\frac{C}{m^{1/q}}+1.
\end{equation}

For each fixed $\varepsilon\in\{0,1\}^{n}$, define $g:\{0,1\}^{m}\to M$ by

$$g(\delta)=f\left(\varepsilon^{\bigcup_{j:\,\delta_{j}=1}A_{j}}\right).$$

Thus, $g(\delta)$ is obtained by flipping the coordinates of $\varepsilon$ in each $A_{j}$ for which $\delta_{j}=1$, leaving the other coordinates unchanged, and then applying $f$.

For each fixed $\varepsilon$, apply the BMW type inequality to $g$. This gives

$$\mathbb{E}_{\delta}d_{M}(g(\delta),g(\overline{\delta}))^{2}
\le B^{2}m^{2/p-1}\sum_{j=1}^{m}\mathbb{E}_{\delta}d_{M}(g(\delta),g(\delta^{(j)}))^{2}.$$

Therefore,

$$\begin{aligned}
\mathbb{E}_{\delta}d_{M}(g(\delta),g(\overline{\delta}))
&\le\left[\mathbb{E}_{\delta}d_{M}(g(\delta),g(\overline{\delta}))^{2}\right]^{1/2}\\
&\le Bm^{1/p-1/2}\left[\sum_{j=1}^{m}\mathbb{E}_{\delta}d_{M}(g(\delta),g(\delta^{(j)}))^{2}\right]^{1/2}.
\end{aligned}$$

Averaging over $\varepsilon$ gives

$$\mathbb{E}_{\varepsilon}\mathbb{E}_{\delta}d_{M}(g(\delta),g(\overline{\delta}))
\le Bm^{1/p-1/2}\mathbb{E}_{\varepsilon}\left[\sum_{j=1}^{m}\mathbb{E}_{\delta}d_{M}(g(\delta),g(\delta^{(j)}))^{2}\right]^{1/2}.$$

For fixed $\delta$, write $S=\bigcup_{j:\delta_{j}=1}A_{j}$. Then $g(\delta)=f(\varepsilon^{S})$ and

$$g(\overline{\delta})=f(\overline{\varepsilon^{S}}).$$

Since $\varepsilon\mapsto\varepsilon^{S}$ preserves the uniform measure,

$$\mathbb{E}_{\varepsilon}d_{M}(g(\delta),g(\overline{\delta}))
=\mathbb{E}_{\varepsilon}d_{M}(f(\varepsilon),f(\overline{\varepsilon})).$$

Thus,
\begin{equation}\label{equation 2.4}
\begin{aligned}
\mathbb{E}_{\varepsilon}d_{M}(f(\varepsilon),f(\overline{\varepsilon}))
&\le Bm^{1/p-1/2}\mathbb{E}_{\varepsilon}\left[\sum_{j=1}^{m}\mathbb{E}_{\delta}d_{M}(g(\delta),g(\delta^{(j)}))^{2}\right]^{1/2}\\
&\le Bm^{1/p}\mathbb{E}_{\varepsilon}\max_{j,\delta}d_{M}(g(\delta),g(\delta^{(j)})).
\end{aligned}
\end{equation}

Now apply Lemma~\ref{lemma 2.1} with $A=A_{j}$. By \eqref{equation 2.2},

$$\mathbb{E}_{\varepsilon}\left|
d_{M}(f(\varepsilon),f(\varepsilon^{A_{j}}))
-\mathbb{E}_{\varepsilon}d_{M}(f(\varepsilon),f(\varepsilon^{A_{j}}))
\right|^{q}\le 1.$$

For fixed $\delta$, again write $S=\bigcup_{k:\delta_{k}=1}A_{k}$. Then

$$g(\delta)=f(\varepsilon^{S}),\qquad
g(\delta^{(j)})=f((\varepsilon^{S})^{A_{j}}).$$

Since $\varepsilon^{S}$ is uniformly distributed on the cube, the preceding estimate gives

$$\mathbb{E}_{\varepsilon}\left|
d_{M}(g(\delta),g(\delta^{(j)}))
-\mathbb{E}_{\varepsilon}d_{M}(f(\varepsilon),f(\varepsilon^{A_{j}}))
\right|^{q}\le 1.$$

Hence, by the monotonicity of $L^{q}$ norms,

$$\mathbb{E}_{\varepsilon}\left|
d_{M}(g(\delta),g(\delta^{(j)}))
-\mathbb{E}_{\varepsilon}d_{M}(f(\varepsilon),f(\varepsilon^{A_{j}}))
\right|\le 1.$$

This holds for every $1\le j\le m$ and every $\delta\in\{0,1\}^{m}$. By \eqref{equation 2.3} and the triangle inequality, bounding the maximum of the absolute deviations by their sum, we obtain

$$\begin{aligned}
\mathbb{E}_{\varepsilon}\max_{j,\delta}d_{M}(g(\delta),g(\delta^{(j)}))
&\le\frac{C}{m^{1/q}}+1\\
&\quad+\sum_{j=1}^{m}\sum_{\delta\in\{0,1\}^{m}}\mathbb{E}_{\varepsilon}\left|d_{M}(g(\delta),g(\delta^{(j)}))-\mathbb{E}_{\varepsilon}d_{M}(f(\varepsilon),f(\varepsilon^{A_{j}}))\right|\\
&\le\frac{C}{m^{1/q}}+1+m2^{m}.
\end{aligned}$$

Substituting this into \eqref{equation 2.4}, we obtain

$$\begin{aligned}
\mathbb{E}_{\varepsilon}d_{M}(f(\varepsilon),f(\overline{\varepsilon}))
&\le Bm^{1/p}\left(\frac{C}{m^{1/q}}+1+m2^{m}\right)\\
&=CBm^{1/p-1/q}+Bm^{1/p}(1+m2^{m}).
\end{aligned}$$

Recall that $Bm^{1/p-1/q}\le\frac{1}{2}$ and $C=2+2Bm^{1/p}(1+m2^{m})$. Consequently,
\begin{equation}\label{equation 2.5}
\mathbb{E}_{\varepsilon}d_{M}(f(\varepsilon),f(\overline{\varepsilon}))
\le\frac{C}{2}+Bm^{1/p}(1+m2^{m})=C-1.
\end{equation}

Finally, by Lemma~\ref{lemma 2.1} with $A=[n]$ and \eqref{equation 2.2},

$$\left(\mathbb{E}_{\varepsilon}\left|
d_{M}(f(\varepsilon),f(\overline{\varepsilon}))
-\mathbb{E}_{\varepsilon}d_{M}(f(\varepsilon),f(\overline{\varepsilon}))
\right|^{q}\right)^{1/q}\le 1.$$

Consequently, by Minkowski's inequality and \eqref{equation 2.5},

$$\begin{aligned}
\left(\mathbb{E}_{\varepsilon}d_{M}(f(\varepsilon),f(\overline{\varepsilon}))^{q}\right)^{1/q}
&\le 1+\mathbb{E}_{\varepsilon}d_{M}(f(\varepsilon),f(\overline{\varepsilon}))\\
&\le 1+(C-1)=C.
\end{aligned}$$

This completes the induction and proves that $M$ has Enflo type $q$.
\end{proof}

\subsection{Failure at the endpoint}\label{subsection 2.1}

By Theorem~\ref{theorem 2.3}, BMW type $p$ implies Enflo type $q$ for every $1<q<p$. It is therefore natural to ask whether one can take $q=p$. For $p=2$ the two inequalities coincide. We show that for every $1<p<2$ the implication fails even for Banach spaces.

Tzafriri \cite{Tzafriri} proved that for every $1<p<2$ there exists a Banach space with equal-norm type $p$ which does not have Rademacher type $p$. Answering a question of Enflo \cite{Enflo1978}, Ivanisvili, van Handel and Volberg \cite{IVV} proved that Rademacher type $p$ and Enflo type $p$ are equivalent for Banach spaces. It therefore suffices to show that equal-norm type $p$ implies BMW type $p$. In fact, we prove that the two notions are equivalent.

We now use the cube $\{-1,1\}^{n}$, so that $\overline{\varepsilon}=-\varepsilon$. Recall that a Banach space $X$ has BMW type $p$, where $1\le p\le 2$, if there exists a constant $B>0$ such that for every integer $n\ge 1$ and every function $f:\{-1,1\}^{n}\to X$,

$$\mathbb{E}_{\varepsilon}\|f(\varepsilon)-f(-\varepsilon)\|_{X}^{2}
\le B^{2}n^{2/p-1}\sum_{i=1}^{n}\mathbb{E}_{\varepsilon}\|f(\varepsilon)-f(\varepsilon^{(i)})\|_{X}^{2}.$$

A Banach space $X$ has equal-norm type $p$, where $1\le p\le 2$, if there exists a constant $C>0$ such that for every integer $n\ge 1$ and every choice of vectors $x_{1},\ldots,x_{n}\in X$,

$$\left(\mathbb{E}_{\varepsilon}\left\|\sum_{i=1}^{n}\varepsilon_{i}x_{i}\right\|_{X}^{2}\right)^{1/2}
\le Cn^{1/p}\max_{1\le i\le n}\|x_{i}\|_{X}.$$

By the Kahane--Khintchine inequality, this is equivalent to the usual definition with the $p$-th moment.

We will use the following inequality of Ivanisvili, van Handel and Volberg \cite[Theorem~1.4]{IVV}.

\begin{theorem}\label{theorem 2.4}
Let $X$ be a Banach space and let $1\le p<\infty$. For every integer $n\ge 1$ and every function $f:\{-1,1\}^{n}\to X$,

$$\left(\mathbb{E}_{\varepsilon}\left\|f(\varepsilon)-\mathbb{E}_{\varepsilon}f(\varepsilon)\right\|_{X}^{p}\right)^{1/p}
\le\frac{\pi}{2}\int_{0}^{\infty}\left(\mathbb{E}_{\varepsilon,\delta}\left\|\sum_{i=1}^{n}\delta_{i}(t)D_{i}f(\varepsilon)\right\|_{X}^{p}\right)^{1/p}\mu(dt),$$

where, for each $t>0$, $\xi_{1}(t),\ldots,\xi_{n}(t)$ are independent random signs, independent of $\varepsilon$, such that

$$\mathbb{P}(\xi_{i}(t)=1)=\frac{1+e^{-t}}{2},\qquad
\mathbb{P}(\xi_{i}(t)=-1)=\frac{1-e^{-t}}{2},$$

and

$$\delta_{i}(t)=\frac{\xi_{i}(t)-e^{-t}}{\sqrt{1-e^{-2t}}}.$$

Here $\mu$ is the probability measure on $(0,\infty)$ given by $\mu(dt)=\frac{2}{\pi}\frac{dt}{\sqrt{e^{2t}-1}}$.
\end{theorem}

\begin{theorem}\label{theorem 2.5}
Let $(X,\|\cdot\|_{X})$ be a Banach space and let $1\le p\le 2$. Then $X$ has BMW type $p$ if and only if it has equal-norm type $p$.
\end{theorem}

\begin{proof}
Suppose first that $X$ has BMW type $p$ with constant $B$. Applying the BMW type inequality to the map $f(\varepsilon)=\sum_{i=1}^{n}\varepsilon_{i}x_{i}$ gives

$$\left(\mathbb{E}_{\varepsilon}\left\|\sum_{i=1}^{n}\varepsilon_{i}x_{i}\right\|_{X}^{2}\right)^{1/2}
\le Bn^{1/p-1/2}\left(\sum_{i=1}^{n}\|x_{i}\|_{X}^{2}\right)^{1/2}
\le Bn^{1/p}\max_{1\le i\le n}\|x_{i}\|_{X}.$$

Thus $X$ has equal-norm type $p$.

For the converse, the case $p=1$ follows from the triangle inequality. If $X$ has equal-norm type $2$, then it has Rademacher type $2$ \cite{HeinrichHinrichs} and hence Enflo type $2$ by \cite{IVV}. Since the Enflo and BMW type inequalities coincide for $p=2$, this proves the assertion in this case.

Suppose now that $X$ has equal-norm type $p$, where $1<p<2$. Then there exists a constant $C>0$ such that for every integer $n\ge 1$ and every choice of vectors $x_{1},\ldots,x_{n}\in X$,

$$\left(\mathbb{E}_{\varepsilon}\left\|\sum_{i=1}^{n}\varepsilon_{i}x_{i}\right\|_{X}^{2}\right)^{1/2}
\le Cn^{1/p}\max_{1\le i\le n}\|x_{i}\|_{X}.$$

Fix $x_{1},\ldots,x_{n}\in X$. Without loss of generality, assume that

$$\|x_{1}\|_{X}\ge\|x_{2}\|_{X}\ge\cdots\ge\|x_{n}\|_{X}.$$

For each $1\le k\le n$, we have

$$k\|x_{k}\|_{X}^{2}\le\sum_{i=1}^{k}\|x_{i}\|_{X}^{2}
\le\sum_{i=1}^{n}\|x_{i}\|_{X}^{2}.$$

Taking the square root gives

$$\|x_{k}\|_{X}\le\frac{1}{\sqrt{k}}\left(\sum_{i=1}^{n}\|x_{i}\|_{X}^{2}\right)^{1/2}.$$

For each $j\ge 0$ such that $2^{j}\le n$, apply the equal-norm inequality to the vectors

$$x_{2^{j}},\ldots,x_{\min\{2^{j+1}-1,n\}}.$$

There are at most $2^{j}$ vectors in the block. Thus, by the preceding estimate,

$$\begin{aligned}
\left(\mathbb{E}_{\varepsilon}\left\|\sum_{i=2^{j}}^{\min\{2^{j+1}-1,n\}}\varepsilon_{i}x_{i}\right\|_{X}^{2}\right)^{1/2}
&\le C2^{j/p}\|x_{2^{j}}\|_{X}\\
&\le C2^{j(1/p-1/2)}\left(\sum_{i=1}^{n}\|x_{i}\|_{X}^{2}\right)^{1/2}.
\end{aligned}$$

By Minkowski's inequality,

$$\begin{aligned}
\left(\mathbb{E}_{\varepsilon}\left\|\sum_{i=1}^{n}\varepsilon_{i}x_{i}\right\|_{X}^{2}\right)^{1/2}
&\le\sum_{\substack{j\ge 0\\2^{j}\le n}}
\left(\mathbb{E}_{\varepsilon}\left\|\sum_{i=2^{j}}^{\min\{2^{j+1}-1,n\}}\varepsilon_{i}x_{i}\right\|_{X}^{2}\right)^{1/2}\\
&\le C\left(\sum_{i=1}^{n}\|x_{i}\|_{X}^{2}\right)^{1/2}
\sum_{\substack{j\ge 0\\2^{j}\le n}}2^{j(1/p-1/2)}.
\end{aligned}$$

Since $1<p<2$, choosing $k$ such that $2^{k}\le n<2^{k+1}$, we obtain

$$\begin{aligned}
\sum_{\substack{j\ge 0\\2^{j}\le n}}2^{j(1/p-1/2)}
&=2^{k(1/p-1/2)}\sum_{j=0}^{k}2^{-j(1/p-1/2)}\\
&\le n^{1/p-1/2}\sum_{j=0}^{\infty}2^{-j(1/p-1/2)}\\
&=\frac{n^{1/p-1/2}}{1-2^{-(1/p-1/2)}}.
\end{aligned}$$

Therefore,
\begin{equation}\label{equation 2.6}
\left(\mathbb{E}_{\varepsilon}\left\|\sum_{i=1}^{n}\varepsilon_{i}x_{i}\right\|_{X}^{2}\right)^{1/2}
\le Kn^{1/p-1/2}\left(\sum_{i=1}^{n}\|x_{i}\|_{X}^{2}\right)^{1/2},
\end{equation}

where $K=\frac{C}{1-2^{-(1/p-1/2)}}$.

Fix $t>0$ and let $\delta'(t)$ be an independent copy of $\delta(t)$. Since $\mathbb{E}\delta_{i}'(t)=0$, by Jensen's inequality,

$$\begin{aligned}
\mathbb{E}_{\delta}\left\|\sum_{i=1}^{n}\delta_{i}(t)x_{i}\right\|_{X}^{2}
&=\mathbb{E}_{\delta}\left\|\mathbb{E}_{\delta'}\sum_{i=1}^{n}(\delta_{i}(t)-\delta_{i}'(t))x_{i}\right\|_{X}^{2}\\
&\le\mathbb{E}_{\delta,\delta'}\left\|\sum_{i=1}^{n}(\delta_{i}(t)-\delta_{i}'(t))x_{i}\right\|_{X}^{2}.
\end{aligned}$$

Since the random variables $\delta_{i}(t)-\delta_{i}'(t)$ are independent and symmetric, multiplying them by independent uniform signs $\varepsilon_{i}$, independent of $\delta(t)$ and $\delta'(t)$, preserves their joint distribution. Thus,

$$\begin{aligned}
\mathbb{E}_{\delta}\left\|\sum_{i=1}^{n}\delta_{i}(t)x_{i}\right\|_{X}^{2}
&\le\mathbb{E}_{\delta,\delta'}\left\|\sum_{i=1}^{n}(\delta_{i}(t)-\delta_{i}'(t))x_{i}\right\|_{X}^{2}\\
&=\mathbb{E}_{\delta,\delta',\varepsilon}\left\|\sum_{i=1}^{n}\varepsilon_{i}(\delta_{i}(t)-\delta_{i}'(t))x_{i}\right\|_{X}^{2}.
\end{aligned}$$

Now, for fixed $\delta,\delta'$, apply \eqref{equation 2.6}. We have

$$\mathbb{E}_{\varepsilon}\left\|\sum_{i=1}^{n}\varepsilon_{i}(\delta_{i}(t)-\delta_{i}'(t))x_{i}\right\|_{X}^{2}
\le K^{2}n^{2/p-1}\sum_{i=1}^{n}|\delta_{i}(t)-\delta_{i}'(t)|^{2}\|x_{i}\|_{X}^{2}.$$

Hence,

$$\mathbb{E}_{\delta}\left\|\sum_{i=1}^{n}\delta_{i}(t)x_{i}\right\|_{X}^{2}
\le K^{2}n^{2/p-1}\sum_{i=1}^{n}\mathbb{E}_{\delta,\delta'}|\delta_{i}(t)-\delta_{i}'(t)|^{2}\|x_{i}\|_{X}^{2}.$$

Since $\mathbb{E}_{\delta}\delta_{i}(t)=0$ and $\mathbb{E}_{\delta}\delta_{i}(t)^{2}=1$, we have

$$\mathbb{E}_{\delta,\delta'}|\delta_{i}(t)-\delta_{i}'(t)|^{2}=2.$$

Therefore,
\begin{equation}\label{equation 2.7}
\mathbb{E}_{\delta}\left\|\sum_{i=1}^{n}\delta_{i}(t)x_{i}\right\|_{X}^{2}
\le 2K^{2}n^{2/p-1}\sum_{i=1}^{n}\|x_{i}\|_{X}^{2}.
\end{equation}

Let $f:\{-1,1\}^{n}\to X$. For each fixed $\varepsilon$, take $x_{i}=D_{i}f(\varepsilon)$ in \eqref{equation 2.7}. This gives

$$\mathbb{E}_{\delta}\left\|\sum_{i=1}^{n}\delta_{i}(t)D_{i}f(\varepsilon)\right\|_{X}^{2}
\le 2K^{2}n^{2/p-1}\sum_{i=1}^{n}\|D_{i}f(\varepsilon)\|_{X}^{2}.$$

Averaging over $\varepsilon$ gives
\begin{equation}\label{equation 2.8}
\mathbb{E}_{\varepsilon,\delta}\left\|\sum_{i=1}^{n}\delta_{i}(t)D_{i}f(\varepsilon)\right\|_{X}^{2}
\le 2K^{2}n^{2/p-1}\sum_{i=1}^{n}\mathbb{E}_{\varepsilon}\|D_{i}f(\varepsilon)\|_{X}^{2}.
\end{equation}

By Theorem~\ref{theorem 2.4} with $p=2$ and \eqref{equation 2.8}, we obtain

$$\begin{aligned}
\left(\mathbb{E}_{\varepsilon}\left\|f(\varepsilon)-\mathbb{E}_{\varepsilon}f(\varepsilon)\right\|_{X}^{2}\right)^{1/2}
&\le\frac{\pi}{2}\int_{0}^{\infty}
\left(\mathbb{E}_{\varepsilon,\delta}\left\|\sum_{i=1}^{n}\delta_{i}(t)D_{i}f(\varepsilon)\right\|_{X}^{2}\right)^{1/2}\mu(dt)\\
&\le\frac{\pi}{2}\int_{0}^{\infty}
\left(2K^{2}n^{2/p-1}\sum_{i=1}^{n}\mathbb{E}_{\varepsilon}\left\|D_{i}f(\varepsilon)\right\|_{X}^{2}\right)^{1/2}\mu(dt)\\
&=\frac{\pi}{\sqrt{2}}Kn^{1/p-1/2}
\left(\sum_{i=1}^{n}\mathbb{E}_{\varepsilon}\left\|D_{i}f(\varepsilon)\right\|_{X}^{2}\right)^{1/2},
\end{aligned}$$

where in the last equality we used $\int_{0}^{\infty}\mu(dt)=1$. By Minkowski's inequality,

$$\left(\mathbb{E}_{\varepsilon}\|f(\varepsilon)-f(-\varepsilon)\|_{X}^{2}\right)^{1/2}
\le\left(\mathbb{E}_{\varepsilon}\|f(\varepsilon)-\mathbb{E}f\|_{X}^{2}\right)^{1/2}
+\left(\mathbb{E}_{\varepsilon}\|f(-\varepsilon)-\mathbb{E}f\|_{X}^{2}\right)^{1/2}.$$

Since $-\varepsilon$ has the same distribution as $\varepsilon$, we have

$$\left(\mathbb{E}_{\varepsilon}\|f(\varepsilon)-f(-\varepsilon)\|_{X}^{2}\right)^{1/2}
\le 2\left(\mathbb{E}_{\varepsilon}\|f(\varepsilon)-\mathbb{E}f\|_{X}^{2}\right)^{1/2}.$$

Hence,

$$\left(\mathbb{E}_{\varepsilon}\|f(\varepsilon)-f(-\varepsilon)\|_{X}^{2}\right)^{1/2}
\le\sqrt{2}\pi Kn^{1/p-1/2}
\left(\sum_{i=1}^{n}\mathbb{E}_{\varepsilon}\left\|D_{i}f(\varepsilon)\right\|_{X}^{2}\right)^{1/2}.$$

Finally, since $D_{i}f(\varepsilon)=(f(\varepsilon)-f(\varepsilon^{(i)}))/2$, we obtain

$$\left(\mathbb{E}_{\varepsilon}\|f(\varepsilon)-f(-\varepsilon)\|_{X}^{2}\right)^{1/2}
\le\frac{\pi}{\sqrt{2}}Kn^{1/p-1/2}
\left(\sum_{i=1}^{n}\mathbb{E}_{\varepsilon}\left\|f(\varepsilon)-f(\varepsilon^{(i)})\right\|_{X}^{2}\right)^{1/2}.$$

Thus $X$ has BMW type $p$.
\end{proof}

Combining the preceding theorem with Tzafriri's result \cite{Tzafriri} and observing that Enflo type $p$ implies Rademacher type $p$, we obtain the following corollary.

\begin{corollary}\label{corollary 2.6}
For every $1<p<2$, there exists a Banach space $X$ with $p_{X}=p$ which has BMW type $p$ but does not have Enflo type $p$.
\end{corollary}

Indeed, $p_{X}\ge p$ since $X$ has BMW type $p$. If $p_{X}>p$, then $X$ would have BMW type $r$ for some $r>p$ and hence Enflo type $p$ by Theorem~\ref{theorem 2.3}, a contradiction.

Thus, for every $1<p<2$, the restriction $q<p$ in Theorem~\ref{theorem 2.3} is necessary even for Banach spaces. Nevertheless, the supremal BMW and Enflo type exponents coincide.

\begin{corollary}\label{corollary 2.7}
For every metric space $M$, we have

$$p_{M}=\sup\{p\in[1,2]:E_{p}(M)<\infty\}.$$
\end{corollary}

\begin{proof}
By Theorem~\ref{theorem 2.2}, we have

$$\sup\{p\in[1,2]:E_{p}(M)<\infty\}\le p_{M}.$$

Conversely, for every $1<q<p_{M}$, there exists $p>q$ such that $\mathrm{BMW}_{p}(M)<\infty$. Consequently, by Theorem~\ref{theorem 2.3}, $E_{q}(M)<\infty$. Since every metric space has Enflo type $1$, the reverse inequality follows.
\end{proof}

Recall that a metric space has nontrivial BMW type if it has BMW type $p$ for some $p>1$, and similarly for Enflo type. Combining the preceding corollary with the theorem of Bourgain, Milman and Wolfson \cite{BMW}, we obtain the following characterization.

\begin{corollary}\label{corollary 2.8}
Let $M$ be a metric space. Then the following assertions are equivalent.

\begin{enumerate}[label=\textup{(\arabic*)}]
\item\label{corollary 2.8 (1)} $M$ has nontrivial BMW type.

\item\label{corollary 2.8 (2)} $M$ has nontrivial Enflo type.

\item\label{corollary 2.8 (3)} $\displaystyle\lim_{n\to\infty}c_{M}(Q_{1}^{n})=\infty.$

\item\label{corollary 2.8 (4)} There exists $n\ge 1$ such that $c_{M}(Q_{1}^{n})>1.$
\end{enumerate}
\end{corollary}

\begin{proof}
The equivalence of \ref{corollary 2.8 (1)} and \ref{corollary 2.8 (2)} follows from the preceding corollary. By the theorem of Bourgain, Milman and Wolfson \cite{BMW}, if $p_{M}=1$, then $c_{M}(Q_{1}^{n})=1$ for every $n\ge 1$, while if $p_{M}>1$, then $c_{M}(Q_{1}^{n})\to\infty$ as $n\to\infty$. This proves the equivalence of \ref{corollary 2.8 (1)}, \ref{corollary 2.8 (3)} and \ref{corollary 2.8 (4)}.
\end{proof}

The equivalence of \ref{corollary 2.8 (2)}, \ref{corollary 2.8 (3)} and \ref{corollary 2.8 (4)} also follows from a result of Li \cite[Theorem~1]{Li}, since $c_{M}(Q_{1}^{n})$ is nondecreasing in $n$.

\section{Counterexample to the metric Maurey--Pisier problem}\label{section 3}

In this section we construct, for every $1<p<2$, a metric space $M_{p}$ whose supremal BMW type and Enflo type exponents are both equal to $p$, but for which the $p$-Hamming cubes do not embed with uniformly bounded distortion. The construction is based on a suitable metric transform of $\ell_{1}$.

We begin by introducing two auxiliary functions that will be used to define the metric on $M_{p}$.

\subsection{Construction of the metric transform}\label{subsection 3.1}

For $u\in\mathbb{R}$, let $\tau(u)=\inf_{k\in\mathbb{Z}}|u-2k|$. Notice that $\tau$ satisfies the following properties
$$0\le\tau(u)\le1,\qquad \tau(u)\le|u|,\qquad |\tau(u)-\tau(v)|\le|u-v|$$
for all $u,v\in\mathbb{R}$. We define $H:\mathbb{R}\to[0,\infty)$ by
$$H(u)=\sum_{i=1}^{\infty}4^{i}\tau(16^{-i}u).$$

Notice that since $0\le \tau(u)\le |u|$ for all $u\in\mathbb{R}$ we have
$$H(u)=\sum_{i=1}^{\infty}4^{i}\tau(16^{-i}u)\le \sum_{i=1}^{\infty}\frac{|u|}{4^{i}}=\frac{|u|}{3}.$$
Thus, $H$ is well defined, and the series defining $H$ converges locally uniformly on $\mathbb{R}$. We will use the following properties of $H$ to construct our counterexample.

\begin{lemma}\label{lemma 3.1}
The function $H$ satisfies the following properties.

\begin{enumerate}[label=\textup{(\arabic*)}]

\item\label{lemma 3.1 (1)}
$H(0)=0$ and, for every integer $j\ge1$,
$$H(16^{j})=\frac{4}{3}4^{j}.$$

\item\label{lemma 3.1 (2)}
For every $u,v\in\mathbb{R}$,
$$|H(u)-H(v)|\le\min\left\{\frac{1}{3}|u-v|,\frac{8}{3}\sqrt{|u-v|}\right\}.$$

\item\label{lemma 3.1 (3)}
For every integer $j\ge1$, every interval of length $4\cdot16^{j}$ contains points $u<v$ such that
$$v-u=16^{j}\qquad\text{and}\qquad H(u)-H(v)\ge\frac{2}{3}4^{j}.$$

\end{enumerate}
\end{lemma}

\begin{proof}
\ref{lemma 3.1 (1)} Clearly, $H(0)=0$. For every integer $j\ge1$, the terms with $i<j$ vanish, while the term with $i=j$ equals $4^{j}$. For $i>j$, we have $\tau(16^{j-i})=16^{j-i}$. Therefore,
$$H(16^{j})=4^{j}+16^{j}\sum_{i=j+1}^{\infty}4^{-i}=\frac{4}{3}4^{j}.$$

\ref{lemma 3.1 (2)} Since $\tau$ is $1$-Lipschitz, we have
$$|H(u)-H(v)|\le\sum_{i=1}^{\infty}4^{-i}|u-v|=\frac{1}{3}|u-v|.$$

Let $|u-v|\ge16$, and choose $N\ge1$ such that
$$4^{N}\le\sqrt{|u-v|}<4^{N+1}.$$

Since $0\le\tau\le1$ and $\tau$ is $1$-Lipschitz, we have
$$\begin{aligned}
|H(u)-H(v)|&\le\sum_{i=1}^{N}4^{i}+\sum_{i=N+1}^{\infty}4^{-i}|u-v|\\
&\le\frac{4}{3}4^{N}+\frac{|u-v|}{3\cdot4^{N}}\\
&\le\frac{4}{3}\sqrt{|u-v|}+\frac{4}{3}\sqrt{|u-v|}\\
&=\frac{8}{3}\sqrt{|u-v|}.
\end{aligned}$$

Now, if $|u-v|<16$, then $\sqrt{|u-v|}<4$. Using the Lipschitz bound above, we have
$$|H(u)-H(v)|\le\frac{1}{3}|u-v|\le\frac{4}{3}\sqrt{|u-v|}\le\frac{8}{3}\sqrt{|u-v|}.$$
This proves the second property.

\ref{lemma 3.1 (3)} Let $[a,a+4\cdot16^{j}]$ be an interval, where $a\in\mathbb{R}$. There exists $k\in\mathbb{Z}$ such that
$$\frac{a16^{-j}-1}{2}\le k<\frac{a16^{-j}-1}{2}+1.$$
Rearranging this inequality gives
$$a\le(2k+1)16^{j}<a+2\cdot16^{j}.$$
Set $u_{0}=(2k+1)16^{j}$ and $v_{0}=u_{0}+16^{j}$. Then $u_{0}<v_{0}$ and both belong to the interval $[a,a+4\cdot16^{j}]$. By the definition of $H$,
$$H(u_{0})-H(v_{0})=\sum_{i=1}^{\infty}4^{i}\bigl(\tau(16^{-i}u_{0})-\tau(16^{-i}v_{0})\bigr).$$

When $i=j$, we have $16^{-j}u_{0}=2k+1$ and $16^{-j}v_{0}=2k+2$, so $\tau(16^{-j}u_{0})=1$ and $\tau(16^{-j}v_{0})=0$. Therefore, the $j$-th term is $4^{j}$.

For $i<j$, we have
$$16^{-i}u_{0}=(2k+1)16^{j-i}\qquad\text{and}\qquad16^{-i}v_{0}=(2k+2)16^{j-i}.$$
Since $j-i\ge1$, both are even integers. Hence
$$\tau(16^{-i}u_{0})=\tau(16^{-i}v_{0})=0.$$
Thus, all terms with $i<j$ vanish.

For $i>j$, since $\tau$ is $1$-Lipschitz and $v_{0}-u_{0}=16^{j}$, we have
$$\sum_{i=j+1}^{\infty}4^{i}\left|\tau(16^{-i}u_{0})-\tau(16^{-i}v_{0})\right|\le16^{j}\sum_{i=j+1}^{\infty}4^{-i}=\frac{1}{3}4^{j}.$$

Thus,
$$H(u_{0})-H(v_{0})\ge4^{j}-\frac{1}{3}4^{j}=\frac{2}{3}4^{j}.$$
This proves the third property.
\end{proof}

In particular, property~\ref{lemma 3.1 (2)} of Lemma~\ref{lemma 3.1} shows that $H$ is continuous on $\mathbb{R}$.

For $1<p<2$, define
$$\varphi_{p}(t)=t^{1/p}2^{(1-1/p)H(\log_{2}t)},\quad t>0,$$
and set $\varphi_{p}(0)=0$.

\begin{lemma}\label{lemma 3.2}
Let $p\in(1,2)$. The function $\varphi_{p}$ satisfies the following properties.

\begin{enumerate}[label=\textup{(\arabic*)}]

\item\label{lemma 3.2 (1)}
$\varphi_{p}(1)=1$ and
$$\varphi_{p}(t)\ge t^{1/p}\qquad(t\ge0).$$

\item\label{lemma 3.2 (2)}
For every $r\ge1$ and $t>0$,
$$r^{\frac{4-p}{3p}}\le\frac{\varphi_{p}(rt)}{\varphi_{p}(t)}\le r^{\frac{p+2}{3p}}.$$

\item\label{lemma 3.2 (3)}
$\varphi_{p}$ is an increasing homeomorphism of $[0,\infty)$ onto itself, and $t\mapsto\varphi_{p}(t)/t$ is decreasing on $(0,\infty)$.

\item\label{lemma 3.2 (4)}
For every $1\le q<p$, there exists $B_{p,q}<\infty$ such that
$$\varphi_{p}(rt)\le B_{p,q}r^{1/q}\varphi_{p}(t)\qquad(r\ge1,\ t>0).$$

\item\label{lemma 3.2 (5)}
For every $1\le q<p$, every $n\ge1$, and every $t_{1},\ldots,t_{n}\ge0$,
$$\varphi_{p}\left(\sum_{i=1}^{n}t_{i}\right)^{q}\le B_{p,q}^{q}\sum_{i=1}^{n}\varphi_{p}(t_{i})^{q},$$
where $B_{p,q}$ is the constant from property~\ref{lemma 3.2 (4)}.

\end{enumerate}
\end{lemma}

\begin{proof}
\ref{lemma 3.2 (1)} By property~\ref{lemma 3.1 (1)} of Lemma~\ref{lemma 3.1}, we have $H(0)=0$, so $\varphi_{p}(1)=1$. Since $H(u)\ge0$ for $u\in\mathbb{R}$, for $t>0$ we have $(1-1/p)H(\log_{2}t)\ge0$. Thus,
$$\varphi_{p}(t)=t^{1/p}2^{(1-1/p)H(\log_{2}t)}\ge t^{1/p}.$$
For $t=0$, the inequality is clear.

\ref{lemma 3.2 (2)} Let $r\ge1$ and $t>0$. By the definition of $\varphi_{p}$, we have
$$\frac{\varphi_{p}(rt)}{\varphi_{p}(t)}=r^{1/p}2^{(1-1/p)(H(\log_{2}(rt))-H(\log_{2}t))}.$$

By property~\ref{lemma 3.1 (2)} of Lemma~\ref{lemma 3.1}, we have
$$-\frac{1}{3}\log_{2}r\le H(\log_{2}(rt))-H(\log_{2}t)\le\frac{1}{3}\log_{2}r.$$
Thus,
$$r^{1/p}2^{-\frac{1}{3}(1-1/p)\log_{2}r}\le\frac{\varphi_{p}(rt)}{\varphi_{p}(t)}\le r^{1/p}2^{\frac{1}{3}(1-1/p)\log_{2}r}.$$
Hence,
$$r^{\frac{4-p}{3p}}\le\frac{\varphi_{p}(rt)}{\varphi_{p}(t)}\le r^{\frac{p+2}{3p}}.$$

\ref{lemma 3.2 (3)} Let $0<t<s$ and put $r=s/t>1$. Using the lower bound from property~\ref{lemma 3.2 (2)}, we have
$$1<\left(\frac{s}{t}\right)^{\frac{4-p}{3p}}\le\frac{\varphi_{p}(s)}{\varphi_{p}(t)}.$$
Thus, $\varphi_{p}$ is strictly increasing.

For the ratio $\varphi_{p}(t)/t$, notice that $\frac{p+2}{3p}<1$. The upper bound from property~\ref{lemma 3.2 (2)} gives
$$\frac{\varphi_{p}(s)}{\varphi_{p}(t)}\le\left(\frac{s}{t}\right)^{\frac{p+2}{3p}}<\frac{s}{t}.$$
Rearranging, we obtain
$$\frac{\varphi_{p}(s)}{s}<\frac{\varphi_{p}(t)}{t}.$$
Thus, $\varphi_{p}(t)/t$ is strictly decreasing.

Finally, $\varphi_{p}$ is continuous on $(0,\infty)$ because $H$ is continuous. For $0<t\le1$, take $r=1/t$ in property~\ref{lemma 3.2 (2)}. Then $r\ge1$ and $rt=1$, so the lower bound and property~\ref{lemma 3.2 (1)} give
$$\left(\frac{1}{t}\right)^{\frac{4-p}{3p}}\le\frac{\varphi_{p}(1)}{\varphi_{p}(t)}=\frac{1}{\varphi_{p}(t)}.$$
Rearranging, we obtain
$$0\le\varphi_{p}(t)\le t^{\frac{4-p}{3p}}\longrightarrow0$$
as $t\to0^{+}$. Since $\varphi_{p}(0)=0$, this proves continuity at zero.

Taking $t=1$ in the lower bound of property~\ref{lemma 3.2 (2)} gives
$$r^{\frac{4-p}{3p}}\le\varphi_{p}(r),\qquad r\ge1.$$
Since the exponent is positive, taking the limit as $r\to\infty$ gives
$$\lim_{r\to\infty}\varphi_{p}(r)=\infty.$$

Since $\varphi_{p}$ is continuous, strictly increasing, and maps $[0,\infty)$ onto itself, it has a continuous and strictly increasing inverse
$$\varphi_{p}^{-1}:[0,\infty)\to[0,\infty).$$
Therefore, $\varphi_{p}$ is a homeomorphism. This proves the third property.

\ref{lemma 3.2 (4)} Let $1\le q<p$, $r\ge1$, and $t>0$. By the definition of $\varphi_{p}$, we have
$$\frac{\varphi_{p}(rt)}{\varphi_{p}(t)}=r^{1/p}2^{(1-1/p)(H(\log_{2}(rt))-H(\log_{2}t))}.$$

By the square-root estimate in property~\ref{lemma 3.1 (2)} of Lemma~\ref{lemma 3.1}, we have
$$\frac{\varphi_{p}(rt)}{\varphi_{p}(t)}\le r^{1/p}2^{\frac{8}{3}(1-1/p)\sqrt{\log_{2}r}}.$$

Now, since $q<p$, notice that
$$\left(\sqrt{\frac{1}{q}-\frac{1}{p}}\sqrt{\log_{2}r}-\frac{4(1-1/p)}{3\sqrt{1/q-1/p}}\right)^{2}\ge0.$$
Expanding and rearranging gives
$$\frac{8}{3}\left(1-\frac{1}{p}\right)\sqrt{\log_{2}r}\le\left(\frac{1}{q}-\frac{1}{p}\right)\log_{2}r+\frac{16(1-1/p)^{2}}{9(1/q-1/p)}.$$
Thus,
$$2^{\frac{8}{3}(1-1/p)\sqrt{\log_{2}r}}\le2^{\frac{16(1-1/p)^{2}}{9(1/q-1/p)}}r^{1/q-1/p}.$$
Therefore,
$$\frac{\varphi_{p}(rt)}{\varphi_{p}(t)}\le2^{\frac{16(1-1/p)^{2}}{9(1/q-1/p)}}r^{1/q}.$$
Thus, property~\ref{lemma 3.2 (4)} holds with
$$B_{p,q}=2^{\frac{16(1-1/p)^{2}}{9(1/q-1/p)}}.$$

\ref{lemma 3.2 (5)} Fix $1\le q<p$ and let $t_{1},\ldots,t_{n}\ge0$. If $\sum_{i=1}^{n}t_{i}=0$, then every $t_{i}=0$, so the inequality is immediate. Suppose that the sum is positive. For each $i$ with $t_{i}>0$, set
$$r=\frac{\sum_{j=1}^{n}t_{j}}{t_{i}}\ge1.$$

Using property~\ref{lemma 3.2 (4)} with $t=t_{i}$, we obtain
$$\varphi_{p}\left(\sum_{j=1}^{n}t_{j}\right)\le B_{p,q}\left(\frac{\sum_{j=1}^{n}t_{j}}{t_{i}}\right)^{1/q}\varphi_{p}(t_{i}).$$
Raising both sides to the power $q$ and rearranging, we get
$$\varphi_{p}(t_{i})^{q}\ge B_{p,q}^{-q}\frac{t_{i}}{\sum_{j=1}^{n}t_{j}}\varphi_{p}\left(\sum_{j=1}^{n}t_{j}\right)^{q}.$$

The same inequality holds when $t_{i}=0$, since both sides are zero. Now summing over $i$, we obtain
$$\begin{aligned}
\sum_{i=1}^{n}\varphi_{p}(t_{i})^{q}&\ge B_{p,q}^{-q}\left(\sum_{i=1}^{n}\frac{t_{i}}{\sum_{j=1}^{n}t_{j}}\right)\varphi_{p}\left(\sum_{j=1}^{n}t_{j}\right)^{q}\\
&=B_{p,q}^{-q}\varphi_{p}\left(\sum_{j=1}^{n}t_{j}\right)^{q},
\end{aligned}$$
because the fractions add up to $1$. Rearranging proves the result.
\end{proof}

The following lemma is a consequence of standard results on metric-preserving functions (see \cite{Dobos}).

\begin{lemma}\label{lemma 3.3}
Let $\varphi:[0,\infty)\to[0,\infty)$ be an increasing homeomorphism with $\varphi(0)=0$. Suppose that $t\mapsto\varphi(t)/t$ is nonincreasing on $(0,\infty)$. For every metric space $(M,d_{M})$, the function
$$d_{\varphi}(x,y)=\varphi(d_{M}(x,y))$$
is a metric on $M$. Moreover, $d_{M}$ and $d_{\varphi}$ induce the same topology and have the same Cauchy sequences. In particular, $(M,d_{\varphi})$ is complete or separable whenever $(M,d_{M})$ is, respectively.
\end{lemma}

\subsection{The counterexample}\label{subsection 3.2}

We now use the function $\varphi_{p}$ to construct the metric space that will serve as our counterexample.

For $p\in(1,2)$, let $M_{p}=\ell_{1}$ equipped with the distance
$$d_{p}(x,y)=\varphi_{p}(\|x-y\|_{1}),\qquad x,y\in\ell_{1}.$$

By property~\ref{lemma 3.2 (3)} of Lemma~\ref{lemma 3.2} and Lemma~\ref{lemma 3.3}, $d_{p}$ is a metric. Moreover, since $\ell_{1}$ is complete and separable, so is $M_{p}$.

For $\varepsilon\in\{0,1\}^{n}$ and $0\le i\le n$, let $\varepsilon^{[i]}$ be the point obtained from $\varepsilon$ by flipping its first $i$ coordinates. In particular $\varepsilon^{[0]}=\varepsilon$ and $\varepsilon^{[n]}=\overline{\varepsilon}$. For $1\le i\le n$, the vertices $\varepsilon^{[i-1]}$ and $\varepsilon^{[i]}$ differ only in coordinate $i$.

\begin{theorem}\label{theorem 3.4}
Let $p\in(1,2)$. The metric space $M_{p}$ has BMW type $q$ and Enflo type $q$ for every $1\le q<p$. Moreover, $M_{p}$ has neither BMW type $p$ nor Enflo type $p$. Consequently, the supremal BMW type and Enflo type exponents of $M_{p}$ are both equal to $p$.
\end{theorem}

\begin{proof}
Fix $1\le q<p$, let $n\ge1$, and let $f:\{0,1\}^{n}\to M_{p}$. For every $\varepsilon\in\{0,1\}^{n}$, by the triangle inequality in $\ell_{1}$, we have
$$\|f(\varepsilon)-f(\overline{\varepsilon})\|_{1}\le\sum_{i=1}^{n}\|f(\varepsilon^{[i-1]})-f(\varepsilon^{[i]})\|_{1}.$$

Since $\varphi_{p}$ is increasing, property~\ref{lemma 3.2 (5)} of Lemma~\ref{lemma 3.2} gives
$$\begin{aligned}
\varphi_{p}\left(\|f(\varepsilon)-f(\overline{\varepsilon})\|_{1}\right)
&\le\varphi_{p}\left(\sum_{i=1}^{n}\|f(\varepsilon^{[i-1]})-f(\varepsilon^{[i]})\|_{1}\right)\\
&\le B_{p,q}\left(\sum_{i=1}^{n}\left[\varphi_{p}\left(\|f(\varepsilon^{[i-1]})-f(\varepsilon^{[i]})\|_{1}\right)\right]^{q}\right)^{1/q}.
\end{aligned}$$

Raising both sides to the power $q$ gives
\begin{equation}\label{equation 3.1}
d_{p}(f(\varepsilon),f(\overline{\varepsilon}))^{q}\le B_{p,q}^{q}\sum_{i=1}^{n}d_{p}\bigl(f(\varepsilon^{[i-1]}),f(\varepsilon^{[i]})\bigr)^{q}.
\end{equation}

Raising both sides to the power $2/q$ gives
$$d_{p}(f(\varepsilon),f(\overline{\varepsilon}))^{2}\le B_{p,q}^{2}\left(\sum_{i=1}^{n}d_{p}\bigl(f(\varepsilon^{[i-1]}),f(\varepsilon^{[i]})\bigr)^{q}\right)^{2/q}.$$

By H\"{o}lder's inequality with exponent $2/q$, we obtain
$$d_{p}(f(\varepsilon),f(\overline{\varepsilon}))^{2}\le B_{p,q}^{2}n^{2/q-1}\sum_{i=1}^{n}d_{p}\bigl(f(\varepsilon^{[i-1]}),f(\varepsilon^{[i]})\bigr)^{2}.$$

For each $i$, $\varepsilon^{[i-1]}$ is uniformly distributed on the cube, and $\varepsilon^{[i]}$ is obtained from $\varepsilon^{[i-1]}$ by flipping coordinate $i$. Averaging over $\varepsilon$ gives
$$\mathbb{E}_{\varepsilon}d_{p}(f(\varepsilon),f(\overline{\varepsilon}))^{2}\le B_{p,q}^{2}n^{2/q-1}\sum_{i=1}^{n}\mathbb{E}_{\varepsilon}d_{p}\bigl(f(\varepsilon),f(\varepsilon^{(i)})\bigr)^{2}.$$
Thus $M_{p}$ has BMW type $q$.

Similarly, averaging \eqref{equation 3.1} over $\varepsilon$ gives
$$\mathbb{E}_{\varepsilon}d_{p}(f(\varepsilon),f(\overline{\varepsilon}))^{q}\le B_{p,q}^{q}\sum_{i=1}^{n}\mathbb{E}_{\varepsilon}d_{p}\bigl(f(\varepsilon),f(\varepsilon^{(i)})\bigr)^{q}.$$
Thus $M_{p}$ has Enflo type $q$.

Now consider the map $f:\{0,1\}^{n}\to M_{p}$ given by
$$f(\varepsilon)=(\varepsilon_{1},\ldots,\varepsilon_{n},0,\ldots).$$
Notice that
$$d_{p}(f(\varepsilon),f(\varepsilon^{(i)}))=\varphi_{p}(1)=1$$
and
$$d_{p}(f(\varepsilon),f(\overline{\varepsilon}))=\varphi_{p}(n).$$

Suppose first that $M_{p}$ has BMW type $p$ with constant $B$. Applying its defining inequality to this map gives
$$\varphi_{p}(n)^{2}\le B^{2}n^{2/p}.$$
Hence, for every $n\ge1$,
$$\frac{\varphi_{p}(n)}{n^{1/p}}\le B.$$

By the definition of $\varphi_{p}$, we have
$$\frac{\varphi_{p}(n)}{n^{1/p}}=2^{(1-1/p)H(\log_{2}n)}.$$

Now take $n=2^{16^{j}}$. Then $\log_{2}n=16^{j}$, and property~\ref{lemma 3.1 (1)} of Lemma~\ref{lemma 3.1} gives
$$H(\log_{2}n)=H(16^{j})=\frac{4}{3}4^{j}.$$
Therefore,
$$\frac{\varphi_{p}(n)}{n^{1/p}}=2^{\frac{4}{3}(1-1/p)4^{j}}\longrightarrow\infty$$
as $j\to\infty$. This is a contradiction. Thus $M_{p}$ does not have BMW type $p$.

For Enflo type $p$, the same map gives the same contradiction. Indeed, if $M_{p}$ has Enflo type $p$ with constant $T$, then
$$\varphi_{p}(n)^{p}\le T^{p}n,$$
which implies $\varphi_{p}(n)/n^{1/p}\le T$ for every $n\ge1$.

Consequently, the supremal BMW type and Enflo type exponents of $M_{p}$ are both equal to $p$.
\end{proof}

Let $P_{p}^{n}$ denote the set $\{0,1,\ldots,n\}$ equipped with the metric $d(i,j)=|i-j|^{1/p}$. The map
$$i\longmapsto(\underbrace{1,\ldots,1}_{i},\underbrace{0,\ldots,0}_{n-i})$$
embeds $P_{p}^{n}$ isometrically into $Q_{p}^{n}$. Indeed, the images of $i$ and $j$ differ in exactly $|i-j|$ coordinates. Therefore,
$$c_{M_{p}}(P_{p}^{n})\le c_{M_{p}}(Q_{p}^{n}).$$
We will show that the distortions of the paths $P_{p}^{n}$ already tend to infinity.

\begin{theorem}\label{theorem 3.5}
Let $p\in(1,2)$. Then
$$\lim_{n\to\infty}c_{M_{p}}(P_{p}^{n})=\infty.$$
Consequently, $c_{M_{p}}(Q_{p}^{n})\to\infty$ as $n\to\infty$.
\end{theorem}

\begin{proof}
Fix $D\ge1$. Let $n\ge2$ and suppose that $f:P_{p}^{n}\to M_{p}$ is a bi-Lipschitz embedding with distortion at most $D$. Write
$$z_{i}=f(i)\in M_{p}$$
for $0\le i\le n$. By the definition of distortion, there is an $s>0$ such that, for every $0\le i,j\le n$,
$$s|i-j|^{1/p}\le\varphi_{p}(\|z_{i}-z_{j}\|_{1})\le Ds|i-j|^{1/p}.$$

Since $\varphi_{p}^{-1}$ is increasing by property~\ref{lemma 3.2 (3)} of Lemma~\ref{lemma 3.2}, applying it to the inequality gives
$$\varphi_{p}^{-1}(s|i-j|^{1/p})\le\|z_{i}-z_{j}\|_{1}\le\varphi_{p}^{-1}(Ds|i-j|^{1/p}).$$

Suppose first that $i\ne j$, and let
$$r=D^{\frac{3p}{4-p}}\quad\text{and}\quad t=\varphi_{p}^{-1}(s|i-j|^{1/p}).$$

By the lower bound in property~\ref{lemma 3.2 (2)} of Lemma~\ref{lemma 3.2}, we have
$$Ds|i-j|^{1/p}\le\varphi_{p}\bigl(D^{\frac{3p}{4-p}}\varphi_{p}^{-1}(s|i-j|^{1/p})\bigr).$$

Again, since $\varphi_{p}^{-1}$ is increasing, we obtain
$$\varphi_{p}^{-1}\bigl(Ds|i-j|^{1/p}\bigr)\le D^{\frac{3p}{4-p}}\varphi_{p}^{-1}(s|i-j|^{1/p}).$$

The same inequality holds when $i=j$, since both sides are zero. Hence
\begin{equation}\label{equation 3.2}
\varphi_{p}^{-1}(s|i-j|^{1/p})\le\|z_{i}-z_{j}\|_{1}\le D^{\frac{3p}{4-p}}\varphi_{p}^{-1}(s|i-j|^{1/p}).
\end{equation}

Fix integers $1\le k\le l\le n$ and write $l=mk+r$, where $0\le r<k$. By the triangle inequality,
$$\|z_{l}-z_{0}\|_{1}\le\sum_{j=1}^{m}\|z_{jk}-z_{(j-1)k}\|_{1}+\|z_{l}-z_{mk}\|_{1}.$$

There are at most $\left\lceil\frac{l}{k}\right\rceil$ nonzero terms on the right. Since $\varphi_{p}^{-1}$ is increasing, \eqref{equation 3.2} gives
$$\varphi_{p}^{-1}(sl^{1/p})\le\|z_{l}-z_{0}\|_{1}\le\left\lceil\frac{l}{k}\right\rceil D^{\frac{3p}{4-p}}\varphi_{p}^{-1}(sk^{1/p}).$$

Since $k\le l$, we have $\left\lceil\frac{l}{k}\right\rceil\le\frac{2l}{k}$. Thus,
$$\varphi_{p}^{-1}(sl^{1/p})\le\|z_{l}-z_{0}\|_{1}\le\frac{2l}{k}D^{\frac{3p}{4-p}}\varphi_{p}^{-1}(sk^{1/p}),$$
and rearranging gives
\begin{equation}\label{equation 3.3}
\frac{\varphi_{p}^{-1}(sl^{1/p})}{l}\le2D^{\frac{3p}{4-p}}\frac{\varphi_{p}^{-1}(sk^{1/p})}{k}.
\end{equation}

Since $\varphi_{p}(\varphi_{p}^{-1}(sl^{1/p}))=sl^{1/p}$, by the definition of $\varphi_{p}$, we have
$$\bigl(\varphi_{p}^{-1}(sl^{1/p})\bigr)^{1/p}2^{(1-1/p)H(\log_{2}(\varphi_{p}^{-1}(sl^{1/p})))}=sl^{1/p}.$$

Taking the logarithm of both sides gives
$$\frac{1}{p}\log_{2}\bigl(\varphi_{p}^{-1}(sl^{1/p})\bigr)+\left(1-\frac{1}{p}\right)H\bigl(\log_{2}(\varphi_{p}^{-1}(sl^{1/p}))\bigr)=\log_{2}s+\frac{1}{p}\log_{2}l.$$

Thus,
$$\frac{1}{p}\log_{2}\left(\frac{\varphi_{p}^{-1}(sl^{1/p})}{l}\right)=\log_{2}s-\left(1-\frac{1}{p}\right)H\bigl(\log_{2}(\varphi_{p}^{-1}(sl^{1/p}))\bigr).$$

Similarly,
$$\frac{1}{p}\log_{2}\left(\frac{\varphi_{p}^{-1}(sk^{1/p})}{k}\right)=\log_{2}s-\left(1-\frac{1}{p}\right)H\bigl(\log_{2}(\varphi_{p}^{-1}(sk^{1/p}))\bigr).$$

Taking the difference gives
$$\begin{aligned}
&\frac{1}{p}\log_{2}\left(\frac{\varphi_{p}^{-1}(sl^{1/p})}{l}\bigg/\frac{\varphi_{p}^{-1}(sk^{1/p})}{k}\right)\\
&\qquad=\left(1-\frac{1}{p}\right)\left(H\bigl(\log_{2}(\varphi_{p}^{-1}(sk^{1/p}))\bigr)-H\bigl(\log_{2}(\varphi_{p}^{-1}(sl^{1/p}))\bigr)\right).
\end{aligned}$$

By \eqref{equation 3.3}, we obtain
\begin{equation}\label{equation 3.4}
\begin{aligned}
&\left(1-\frac{1}{p}\right)\left(H\bigl(\log_{2}(\varphi_{p}^{-1}(sk^{1/p}))\bigr)-H\bigl(\log_{2}(\varphi_{p}^{-1}(sl^{1/p}))\bigr)\right)\\
&\qquad\le\frac{1}{p}+\frac{3}{4-p}\log_{2}D.
\end{aligned}
\end{equation}

We next show that the length of the interval
$$\left[\log_{2}\varphi_{p}^{-1}(s),\log_{2}\varphi_{p}^{-1}(sn^{1/p})\right]$$
tends to infinity as $n\to\infty$, uniformly in $s>0$. Take
$$t=\varphi_{p}^{-1}(s)\quad\text{and}\quad r=\frac{\varphi_{p}^{-1}(sn^{1/p})}{\varphi_{p}^{-1}(s)}.$$

Then $r\ge1$, and
$$\frac{\varphi_{p}(rt)}{\varphi_{p}(t)}=n^{1/p}.$$

By the upper bound in property~\ref{lemma 3.2 (2)} of Lemma~\ref{lemma 3.2},
$$n^{1/p}\le\left(\frac{\varphi_{p}^{-1}(sn^{1/p})}{\varphi_{p}^{-1}(s)}\right)^{\frac{p+2}{3p}}.$$

Taking logarithms and rearranging gives
\begin{equation}\label{equation 3.5}
\frac{3}{p+2}\log_{2}n\le\log_{2}\bigl(\varphi_{p}^{-1}(sn^{1/p})\bigr)-\log_{2}\bigl(\varphi_{p}^{-1}(s)\bigr).
\end{equation}

For every $1\le k<n$, take
$$t=\varphi_{p}^{-1}(sk^{1/p})\quad\text{and}\quad r=\frac{\varphi_{p}^{-1}(s(k+1)^{1/p})}{\varphi_{p}^{-1}(sk^{1/p})}.$$

Because $\varphi_{p}^{-1}$ is increasing, $r\ge1$. Using the lower bound in property~\ref{lemma 3.2 (2)} of Lemma~\ref{lemma 3.2} gives
$$r^{\frac{4-p}{3p}}\le\frac{s(k+1)^{1/p}}{sk^{1/p}}=\left(\frac{k+1}{k}\right)^{1/p}.$$

Rearranging and taking logarithms gives
\begin{equation}\label{equation 3.6}
\begin{aligned}
&\log_{2}\bigl(\varphi_{p}^{-1}(s(k+1)^{1/p})\bigr)-\log_{2}\bigl(\varphi_{p}^{-1}(sk^{1/p})\bigr)\\
&\qquad\le\frac{3}{4-p}\log_{2}\left(1+\frac{1}{k}\right)\le\frac{3}{4-p}.
\end{aligned}
\end{equation}

Since $D$ is fixed, we may choose an integer $j\ge1$ so large that
$$\left(1-\frac{1}{p}\right)\left(\frac{2}{3}4^{j}-\frac{2}{4-p}\right)>\frac{1}{p}+\frac{3}{4-p}\log_{2}D.$$

For this choice of $j$, take $n$ sufficiently large so that
$$\frac{3}{p+2}\log_{2}n\ge4\cdot16^{j}.$$

By \eqref{equation 3.5}, the interval
$$\left[\log_{2}\varphi_{p}^{-1}(s),\log_{2}\varphi_{p}^{-1}(sn^{1/p})\right]$$
has length at least $4\cdot16^{j}$ for every $s>0$. Applying property~\ref{lemma 3.1 (3)} of Lemma~\ref{lemma 3.1} to a closed subinterval of length $4\cdot16^{j}$, we obtain points $u<v$ such that
$$H(u)-H(v)\ge\frac{2}{3}4^{j}.$$

Now, since the points
$$\log_{2}\bigl(\varphi_{p}^{-1}(sk^{1/p})\bigr),\quad 1\le k\le n,$$
partition the interval, there exist $1\le k\le l<n$ such that
$$u\in\bigl[\log_{2}(\varphi_{p}^{-1}(sk^{1/p})),\log_{2}(\varphi_{p}^{-1}(s(k+1)^{1/p}))\bigr]$$
and
$$v\in\bigl[\log_{2}(\varphi_{p}^{-1}(sl^{1/p})),\log_{2}(\varphi_{p}^{-1}(s(l+1)^{1/p}))\bigr].$$

By \eqref{equation 3.6}, both intervals have length at most $\frac{3}{4-p}$. Therefore, by property~\ref{lemma 3.1 (2)} of Lemma~\ref{lemma 3.1}, we have
$$H\bigl(\log_{2}(\varphi_{p}^{-1}(sk^{1/p}))\bigr)\ge H(u)-\frac{1}{4-p}$$
and
$$H\bigl(\log_{2}(\varphi_{p}^{-1}(sl^{1/p}))\bigr)\le H(v)+\frac{1}{4-p}.$$

Thus,
$$\begin{aligned}
&H\bigl(\log_{2}(\varphi_{p}^{-1}(sk^{1/p}))\bigr)-H\bigl(\log_{2}(\varphi_{p}^{-1}(sl^{1/p}))\bigr)\\
&\qquad\ge H(u)-H(v)-\frac{2}{4-p}.
\end{aligned}$$

Since $H(u)-H(v)\ge\frac{2}{3}4^{j}$, we obtain
$$\begin{aligned}
&H\bigl(\log_{2}(\varphi_{p}^{-1}(sk^{1/p}))\bigr)-H\bigl(\log_{2}(\varphi_{p}^{-1}(sl^{1/p}))\bigr)\\
&\qquad\ge\frac{2}{3}4^{j}-\frac{2}{4-p}.
\end{aligned}$$

Combining this with \eqref{equation 3.4} gives
$$\left(1-\frac{1}{p}\right)\left(\frac{2}{3}4^{j}-\frac{2}{4-p}\right)\le\frac{1}{p}+\frac{3}{4-p}\log_{2}D.$$

This contradicts our choice of $j$. Hence, for all sufficiently large $n$, there is no bi-Lipschitz embedding of $P_{p}^{n}$ into $M_{p}$ with distortion at most $D$. It follows that $c_{M_{p}}(P_{p}^{n})\ge D$ for all such $n$. Since $D\ge1$ was arbitrary, we conclude that
$$c_{M_{p}}(P_{p}^{n})\longrightarrow\infty\qquad\text{as }n\to\infty.$$

Finally, since $P_{p}^{n}$ embeds isometrically into $Q_{p}^{n}$, we have
$$c_{M_{p}}(Q_{p}^{n})\longrightarrow\infty\qquad\text{as }n\to\infty.$$
\end{proof}

\section{Characterization of uniform cube embeddings}\label{section 4}

In the preceding section we constructed, for each $1<p<2$, a metric space with supremal BMW type exponent $p$ for which the distortions of $Q_{p}^{n}$ tend to infinity. We now characterize the metric spaces $M$ into which the cubes $Q_{p}^{n}$ embed with uniformly bounded distortion.

Recall that, for $1\le p<\infty$,
$$Q_{p}^{n}=(\{0,1\}^{n},\|\cdot\|_{p}).$$

Thus, if $x,y\in\{0,1\}^{n}$ differ in $k$ coordinates, then

$$\|x-y\|_{p}=k^{1/p}.$$

Thus, for $1<p<2$, the cubes $Q_{p}^{n}$ embed into $M$ with uniformly bounded distortion if and only if

$$\sup_{n\ge 1}c_{M}(Q_{p}^{n})<\infty.$$

For $1\le p\le 2$ and $n\ge 1$, let $\mathrm{BMW}_{p}^{n}(M)$ denote the least nonnegative constant $B$ such that

$$\mathbb{E}_{\varepsilon}
d_{M}\bigl(f(\varepsilon),f(\overline{\varepsilon})\bigr)^{2}
\le B^{2}n^{2/p-1}
\sum_{i=1}^{n}\mathbb{E}_{\varepsilon}
d_{M}\bigl(f(\varepsilon),f(\varepsilon^{(i)})\bigr)^{2}$$

for every map $f:\{0,1\}^{n}\to M$. Thus

$$\mathrm{BMW}_{p}(M)=\sup_{n\ge1}\mathrm{BMW}_{p}^{n}(M).$$

We recall three results concerning these constants and the variance of a function of independent random variables.

\begin{lemma}[{\cite[Lemma~6.5]{NaorSpectral}}]\label{lemma 4.1}
Let $M$ be a metric space with at least two points, and let $p_{M}$ be its supremal BMW type exponent. Then, for every $n\ge1$,

$$\mathrm{BMW}_{p_{M}}^{n}(M)\ge1.$$
\end{lemma}

\begin{lemma}[Efron--Stein inequality, {\cite[Theorem~3.1]{BLM}}]\label{lemma 4.2}
Let $Y_{1},\ldots,Y_{N}$ be independent random variables and let $W=g(Y_{1},\ldots,Y_{N})$ be square integrable. For each $i$, let $Y_{i}'$ be an independent copy of $Y_{i}$, independent of $Y_{1},\ldots,Y_{N}$, and put

$$W_{i}'=g(Y_{1},\ldots,Y_{i-1},Y_{i}',Y_{i+1},\ldots,Y_{N}).$$

Then

$$\operatorname{Var}(W)\le \frac{1}{2}\sum_{i=1}^{N}\mathbb{E}(W-W_{i}')^{2}.$$
\end{lemma}

\begin{lemma}[Bourgain--Milman--Wolfson, {\cite[Section~2.3]{BMW}}]\label{lemma 4.3}
Let $M$ be a metric space and let $1\le p\le2$. Then, for every $m,n\ge1$,

$$\mathrm{BMW}_{p}^{mn}(M)\le \mathrm{BMW}_{p}^{m}(M)\mathrm{BMW}_{p}^{n}(M).$$
\end{lemma}

The submultiplicativity in Lemma~\ref{lemma 4.3} is used in the proof of Lemma~\ref{lemma 4.1}. We first show that if a metric space attains its supremal BMW type exponent and this exponent lies in $(1,2)$, then the corresponding Hamming cubes embed uniformly into the space.

\begin{theorem}\label{theorem 4.4}
Let $M$ be a metric space such that $1<p_{M}<2$ and $\mathrm{BMW}_{p_{M}}(M)<\infty$. Then

$$\sup_{d\ge1}c_{M}(Q_{p_{M}}^{d})\le\limsup_{n\to\infty}\mathrm{BMW}_{p_{M}}^{n}(M)\le\mathrm{BMW}_{p_{M}}(M).$$
\end{theorem}

\begin{proof}
Fix $d\ge 1$ and set $C=\limsup_{n\to\infty}\mathrm{BMW}_{p_{M}}^{n}(M)$. By Lemma~\ref{lemma 4.1} and the definition of $\mathrm{BMW}_{p_{M}}(M)$,

$$1\le C\le\mathrm{BMW}_{p_{M}}(M)<\infty.$$

It remains to prove that $c_{M}(Q_{p_{M}}^{d})\le C$. To this end, it suffices to construct, for every $D>C$, a map $G_{0}:\{0,1\}^{d}\to M$ and a number $s>0$ such that

$$s\|u-v\|_{p_{M}}\le d_{M}(G_{0}(u),G_{0}(v))\le Ds\|u-v\|_{p_{M}}$$

for every $u,v\in\{0,1\}^{d}$.

We will construct $G_{0}$ from a map $f:\{0,1\}^{N}\to M$ which nearly attains $\mathrm{BMW}_{p_{M}}^{N}(M)$ for a suitably chosen $N$. We will first estimate the second moments of the distances between the images of pairs of vertices under a random map $G:\{0,1\}^{d}\to M$. A variance estimate will then allow us to choose a single realization for which the required bounds hold simultaneously for all pairs.

Fix $N\ge 1$ and a nonconstant map $f:\{0,1\}^{N}\to M$. Since the cube is connected, at least one edge has distinct images. Rescaling $d_{M}$ by a positive constant, we may therefore assume that

$$\sum_{i=1}^{N}\mathbb{E}_{\varepsilon}
d_{M}\bigl(f(\varepsilon),f(\varepsilon^{(i)})\bigr)^{2}=N.$$

This rescaling leaves all BMW constants and all distortions unchanged.

Let $\varepsilon$ be uniform on $\{0,1\}^{N}$. Fix $0\le\theta\le 1$ and let $\eta$ be obtained from $\varepsilon$ by flipping each coordinate with probability $\theta$, with the flips independent of one another and of $\varepsilon$. Put

$$W=d_{M}(f(\varepsilon),f(\eta)).$$

For vertices $u,v$ differing in $r$ coordinates, we will arrange that $d_{M}(G(u),G(v))$ has the same distribution as $W$ with $\theta=r/L$ for a suitable integer $L>d$.

When $\theta=1$, we have $\eta=\overline{\varepsilon}$ and hence

$$\mathbb{E}W^{2}=\mathbb{E}_{\varepsilon}d_{M}(f(\varepsilon),f(\overline{\varepsilon}))^{2}.$$

Each pair $(\varepsilon_{i},\eta_{i})$ depends only on $\varepsilon_{i}$ and the decision to flip coordinate $i$. Hence the pairs $(\varepsilon_{1},\eta_{1}),\ldots,(\varepsilon_{N},\eta_{N})$ are independent. Moreover, $\eta$ is uniform on $\{0,1\}^{N}$, since flipping a fixed set of coordinates preserves the uniform distribution.

For each $1\le i\le N$, replace $(\varepsilon_{i},\eta_{i})$ by an independent copy $(\varepsilon_{i}',\eta_{i}')$. Denote the resulting vertices by $\widetilde{\varepsilon}^{\,i}$ and $\widetilde{\eta}^{\,i}$ and put

$$W_{i}'=d_{M}(f(\widetilde{\varepsilon}^{\,i}),f(\widetilde{\eta}^{\,i})).$$

By the Efron--Stein inequality (Lemma~\ref{lemma 4.2}), we obtain

$$\operatorname{Var}(W)\le \frac{1}{2}\sum_{i=1}^{N}\mathbb{E}|W-W_{i}'|^{2}.$$

By the reverse triangle inequality,

$$\begin{aligned}
|W-W_{i}'|&=|d_{M}(f(\varepsilon),f(\eta))-d_{M}(f(\widetilde{\varepsilon}^{\,i}),f(\widetilde{\eta}^{\,i}))|\\
&\le |d_{M}(f(\varepsilon),f(\eta))-d_{M}(f(\widetilde{\varepsilon}^{\,i}),f(\eta))|\\
&\quad+|d_{M}(f(\widetilde{\varepsilon}^{\,i}),f(\eta))-d_{M}(f(\widetilde{\varepsilon}^{\,i}),f(\widetilde{\eta}^{\,i}))|\\
&\le d_{M}(f(\varepsilon),f(\widetilde{\varepsilon}^{\,i}))+d_{M}(f(\eta),f(\widetilde{\eta}^{\,i})).
\end{aligned}$$

Squaring both sides and using $(a+b)^{2}\le 2a^{2}+2b^{2}$, we obtain

$$\begin{aligned}
\mathbb{E}_{\varepsilon,\eta,\varepsilon_{i}',\eta_{i}'}|W-W_{i}'|^{2}
&\le 2\mathbb{E}_{\varepsilon,\varepsilon_{i}'}
d_{M}(f(\varepsilon),f(\widetilde{\varepsilon}^{\,i}))^{2}\\
&\quad+2\mathbb{E}_{\eta,\eta_{i}'}
d_{M}(f(\eta),f(\widetilde{\eta}^{\,i}))^{2}.
\end{aligned}$$

Since $\varepsilon_{i}'$ is an independent copy of $\varepsilon_{i}$, for fixed $\varepsilon$ we have

$$\begin{aligned}
\mathbb{E}_{\varepsilon_{i}'}d_{M}(f(\varepsilon),f(\widetilde{\varepsilon}^{\,i}))^{2}
&=\frac{1}{2}d_{M}(f(\varepsilon),f(\varepsilon))^{2}
+\frac{1}{2}d_{M}(f(\varepsilon),f(\varepsilon^{(i)}))^{2}\\
&=\frac{1}{2}d_{M}(f(\varepsilon),f(\varepsilon^{(i)}))^{2}.
\end{aligned}$$

Similarly, since $\eta_{i}'$ is an independent copy of $\eta_{i}$, for fixed $\eta$ we have

$$\mathbb{E}_{\eta_{i}'}d_{M}(f(\eta),f(\widetilde{\eta}^{\,i}))^{2}
=\frac{1}{2}d_{M}(f(\eta),f(\eta^{(i)}))^{2}.$$

Averaging over $\varepsilon$ and $\eta$, respectively, and using the fact that both are uniformly distributed on $\{0,1\}^{N}$, we obtain

$$\begin{aligned}
\mathbb{E}|W-W_{i}'|^{2}
&\le \mathbb{E}_{\varepsilon}d_{M}(f(\varepsilon),f(\varepsilon^{(i)}))^{2}
+\mathbb{E}_{\eta}d_{M}(f(\eta),f(\eta^{(i)}))^{2}\\
&=2\mathbb{E}_{\varepsilon}d_{M}(f(\varepsilon),f(\varepsilon^{(i)}))^{2}.
\end{aligned}$$

Consequently, by the Efron--Stein inequality and our normalization, we have

$$\begin{aligned}
\operatorname{Var}(W)
&\le \frac{1}{2}\sum_{i=1}^{N}\mathbb{E}|W-W_{i}'|^{2}\\
&\le \sum_{i=1}^{N}\mathbb{E}_{\varepsilon}d_{M}(f(\varepsilon),f(\varepsilon^{(i)}))^{2}=N.
\end{aligned}$$

Notice that

$$\begin{aligned}
\mathbb{E}\left|W-(\mathbb{E}W^{2})^{1/2}\right|^{2}
&=\mathbb{E}(W^{2}-2W(\mathbb{E}W^{2})^{1/2}+\mathbb{E}W^{2})\\
&=2\mathbb{E}W^{2}-2\mathbb{E}W(\mathbb{E}W^{2})^{1/2}\\
&=2(\mathbb{E}W^{2})^{1/2}((\mathbb{E}W^{2})^{1/2}-\mathbb{E}W).
\end{aligned}$$

Since $W\ge 0$, the Cauchy--Schwarz inequality gives $0\le\mathbb{E}W\le(\mathbb{E}W^{2})^{1/2}$. It follows that

$$\begin{aligned}
&2(\mathbb{E}W^{2})^{1/2}
\left((\mathbb{E}W^{2})^{1/2}-\mathbb{E}W\right)\\
&\qquad\le 2\left((\mathbb{E}W^{2})^{1/2}+\mathbb{E}W\right)
\left((\mathbb{E}W^{2})^{1/2}-\mathbb{E}W\right)\\
&\qquad=2\left(\mathbb{E}W^{2}-(\mathbb{E}W)^{2}\right)\\
&\qquad=2\operatorname{Var}(W)\le 2N.
\end{aligned}$$

Hence

$$\mathbb{E}\left|W-(\mathbb{E}W^{2})^{1/2}\right|^{2}\le 2N.$$

We next obtain a lower bound for $\mathbb{E}W^{2}$ when $\theta=1/m$. First let $m\ge 2$ be an integer, and let $J_{1},\ldots,J_{N}$ be independent and uniformly distributed on $\{1,\ldots,m\}$. Let $x$ be uniform on $\{0,1\}^{N}$ and independent of $J=(J_{1},\ldots,J_{N})$. Define $g:\{0,1\}^{m}\to M$ by

$$g(u)=f(x_{1}+u_{J_{1}},\ldots,x_{N}+u_{J_{N}}),$$

where addition is taken modulo $2$. Replacing $u$ by $\overline{u}$ flips all $N$ coordinates of the argument of $f$. Replacing $u$ by $u^{(j)}$ flips precisely those coordinates $i$ for which $J_{i}=j$, each independently with probability $1/m$.

For fixed $x$ and $J$, applying the BMW inequality to $g$ gives

$$\mathbb{E}_{u}d_{M}(g(u),g(\overline{u}))^{2}
\le\mathrm{BMW}_{p_{M}}^{m}(M)^{2}m^{2/p_{M}-1}
\sum_{j=1}^{m}\mathbb{E}_{u}d_{M}(g(u),g(u^{(j)}))^{2}.$$

For every fixed $u\in\{0,1\}^{m}$, we claim that

$$\mathbb{E}_{x,J}d_{M}(g(u),g(\overline{u}))^{2}
=\mathbb{E}_{\varepsilon}d_{M}(f(\varepsilon),f(\overline{\varepsilon}))^{2}.$$

Indeed, fix $u$ and $J$. For every $1\le i\le N$, we have

$$x_{i}+\overline{u}_{J_{i}}=x_{i}+u_{J_{i}}+1
=\overline{x_{i}+u_{J_{i}}}.$$

Put $\varepsilon=(x_{1}+u_{J_{1}},\ldots,x_{N}+u_{J_{N}})$. Then $g(u)=f(\varepsilon)$ and $g(\overline{u})=f(\overline{\varepsilon})$.

Since $u$ and $J$ are fixed, the map $x\mapsto(x_{1}+u_{J_{1}},\ldots,x_{N}+u_{J_{N}})$ is a bijection of $\{0,1\}^{N}$ onto itself. Consequently,

$$\begin{aligned}
\mathbb{E}_{x}d_{M}(g(u),g(\overline{u}))^{2}
&=\frac{1}{2^{N}}\sum_{x\in\{0,1\}^{N}}d_{M}(g(u),g(\overline{u}))^{2}\\
&=\frac{1}{2^{N}}\sum_{\varepsilon\in\{0,1\}^{N}}d_{M}(f(\varepsilon),f(\overline{\varepsilon}))^{2}\\
&=\mathbb{E}_{\varepsilon}d_{M}(f(\varepsilon),f(\overline{\varepsilon}))^{2}.
\end{aligned}$$

Since the right-hand side is independent of $J$, averaging over $J$ gives the desired identity.

We also claim that for every fixed $u\in\{0,1\}^{m}$ and every $1\le j\le m$,

$$\mathbb{E}_{x,J}d_{M}(g(u),g(u^{(j)}))^{2}
=\mathbb{E}_{\varepsilon,\eta}d_{M}(f(\varepsilon),f(\eta))^{2},$$

where $\eta$ is obtained from $\varepsilon$ by flipping each coordinate independently with probability $\theta=1/m$. Indeed, fix $u$ and $j$ and put

$$A=\{i\in[N]:J_{i}=j\}.$$

Notice that, for every $1\le i\le N$,

$$x_{i}+(u^{(j)})_{J_{i}}=\begin{cases}
x_{i}+u_{J_{i}},&i\notin A,\\
x_{i}+u_{J_{i}}+1,&i\in A,
\end{cases}$$

where addition is taken modulo $2$. With $\varepsilon$ as above, we have $g(u)=f(\varepsilon)$ and $g(u^{(j)})=f(\varepsilon^{A})$.

Since, for fixed $J$, the substitution $x\mapsto\varepsilon$ preserves the uniform probability measure, we have

$$\mathbb{E}_{x}d_{M}(g(u),g(u^{(j)}))^{2}
=\mathbb{E}_{\varepsilon}d_{M}(f(\varepsilon),f(\varepsilon^{A}))^{2}.$$

Moreover, since $J_{1},\ldots,J_{N}$ are independent and uniformly distributed on $\{1,\ldots,m\}$, for every $S\subseteq[N]$, we have

$$\begin{aligned}
\mathbb{P}(A=S)
&=\prod_{i\in S}\mathbb{P}(J_{i}=j)
\prod_{i\notin S}\mathbb{P}(J_{i}\ne j)\\
&=\left(\frac{1}{m}\right)^{|S|}
\left(1-\frac{1}{m}\right)^{N-|S|}.
\end{aligned}$$

Consequently, averaging over $J_{1},\ldots,J_{N}$, we obtain

$$\begin{aligned}
&\mathbb{E}_{x,J}d_{M}(g(u),g(u^{(j)}))^{2}\\
&\qquad=\mathbb{E}_{J}\mathbb{E}_{\varepsilon}d_{M}(f(\varepsilon),f(\varepsilon^{A}))^{2}\\
&\qquad=\sum_{S\subseteq[N]}\mathbb{P}(A=S)\mathbb{E}_{\varepsilon}d_{M}(f(\varepsilon),f(\varepsilon^{S}))^{2}\\
&\qquad=\sum_{S\subseteq[N]}\left(\frac{1}{m}\right)^{|S|}
\left(1-\frac{1}{m}\right)^{N-|S|}
\mathbb{E}_{\varepsilon}d_{M}(f(\varepsilon),f(\varepsilon^{S}))^{2}\\
&\qquad=\mathbb{E}_{\varepsilon,\eta}d_{M}(f(\varepsilon),f(\eta))^{2},
\end{aligned}$$

where the last equality follows from the definition of $\eta$ with $\theta=1/m$.

Averaging the BMW inequality for $g$ over $x$ and $J$ and interchanging the expectations, we obtain

$$\begin{aligned}
\mathbb{E}_{u}\mathbb{E}_{x,J}d_{M}(g(u),g(\overline{u}))^{2}
&\le\mathrm{BMW}_{p_{M}}^{m}(M)^{2}m^{2/p_{M}-1}
\sum_{j=1}^{m}\mathbb{E}_{u}\mathbb{E}_{x,J}d_{M}(g(u),g(u^{(j)}))^{2}.
\end{aligned}$$

Using the preceding identities, we see that the inner expectations do not depend on $u$ and that the second one is also independent of $j$. Thus, we obtain

\begin{equation}\label{equation 4.1}
\begin{aligned}
\mathbb{E}_{\varepsilon}d_{M}(f(\varepsilon),f(\overline{\varepsilon}))^{2}
&\le\mathrm{BMW}_{p_{M}}^{m}(M)^{2}m^{2/p_{M}-1}
\sum_{j=1}^{m}\mathbb{E}_{\varepsilon,\eta}d_{M}(f(\varepsilon),f(\eta))^{2}\\
&=\mathrm{BMW}_{p_{M}}^{m}(M)^{2}m^{2/p_{M}}
\mathbb{E}_{\varepsilon,\eta}d_{M}(f(\varepsilon),f(\eta))^{2},
\end{aligned}
\end{equation}

where $\theta=1/m$. For $m=1$, equality holds in \eqref{equation 4.1} since $\eta=\overline{\varepsilon}$ and $\mathrm{BMW}_{p_{M}}^{1}(M)=1$.

The left-hand side of \eqref{equation 4.1} is independent of $m$. Thus, by choosing a single normalized map $f$ for which the average squared distance between the images of opposite vertices is large, we obtain lower bounds for $\mathbb{E}W^{2}$ at all $\theta=1/m$.

We now establish the corresponding upper bound. Fix $0<\theta<1$ and let $A=\{i\in[N]:\varepsilon_{i}\ne\eta_{i}\}$. Once we fix $A$ and the coordinates outside $A$, the vertices $\varepsilon$ and $\eta$ are opposite vertices of a face of dimension $|A|$. This is the face on which we will apply the BMW inequality when $|A|\ge 1$.

For $0\le k\le N$, we have $\mathbb{P}(|A|=k)>0$. By the definition of conditional expectation,

$$\mathbb{E}[W^{2}\mid |A|=k]
=\frac{1}{\mathbb{P}(|A|=k)}
\sum_{x,y\in\{0,1\}^{N}}d_{M}(f(x),f(y))^{2}
\mathbb{P}(\varepsilon=x,\,\eta=y,\,|A|=k).$$

Since $\eta=\varepsilon^{A}$, we obtain

$$\mathbb{E}[W^{2}\mid |A|=k]
=\frac{1}{\mathbb{P}(|A|=k)}
\sum_{x\in\{0,1\}^{N}}
\sum_{\substack{S\subseteq[N]\\|S|=k}}
d_{M}(f(x),f(x^{S}))^{2}
\mathbb{P}(\varepsilon=x,A=S).$$

Since the coordinates are flipped independently of the original vertex $\varepsilon$, the random set $A$ is independent of $\varepsilon$. Hence, for every $S\subseteq[N]$ with $|S|=k$, we have

$$\begin{aligned}
\mathbb{P}(\varepsilon=x,A=S)
&=\mathbb{P}(\varepsilon=x)\mathbb{P}(A=S)\\
&=\frac{1}{2^{N}}\theta^{k}(1-\theta)^{N-k}.
\end{aligned}$$

On the other hand,

$$\mathbb{P}(|A|=k)=\binom{N}{k}\theta^{k}(1-\theta)^{N-k}.$$

Consequently, for every $S\subseteq[N]$ of cardinality $k$,

$$\frac{\mathbb{P}(\varepsilon=x,A=S)}{\mathbb{P}(|A|=k)}
=\frac{1}{2^{N}\binom{N}{k}}.$$

Substituting the above equality into our previous expression and interchanging the order of summation, we obtain

$$\begin{aligned}
\mathbb{E}[W^{2}\mid |A|=k]
&=\frac{1}{2^{N}\binom{N}{k}}
\sum_{x\in\{0,1\}^{N}}
\sum_{\substack{S\subseteq[N]\\|S|=k}}
d_{M}(f(x),f(x^{S}))^{2}\\
&=\frac{1}{\binom{N}{k}}
\sum_{\substack{S\subseteq[N]\\|S|=k}}
\frac{1}{2^{N}}\sum_{x\in\{0,1\}^{N}}
d_{M}(f(x),f(x^{S}))^{2}\\
&=\frac{1}{\binom{N}{k}}
\sum_{\substack{S\subseteq[N]\\|S|=k}}
\mathbb{E}_{\varepsilon}d_{M}(f(\varepsilon),f(\varepsilon^{S}))^{2}.
\end{aligned}$$

Now fix $S\subseteq[N]$ with $|S|=k\ge1$. Fixing the coordinates outside $S$, applying the BMW inequality in dimension $k$ and then averaging over the coordinates outside $S$, we obtain

$$\begin{aligned}
&\mathbb{E}_{\varepsilon}d_{M}(f(\varepsilon),f(\varepsilon^{S}))^{2}\\
&\qquad\le\mathrm{BMW}_{p_{M}}^{k}(M)^{2}k^{2/p_{M}-1}
\sum_{i\in S}\mathbb{E}_{\varepsilon}d_{M}(f(\varepsilon),f(\varepsilon^{(i)}))^{2}.
\end{aligned}$$

Substituting this inequality into the preceding identity and interchanging the order of summation, we obtain

$$\begin{aligned}
\mathbb{E}[W^{2}\mid |A|=k]
&\le\frac{\mathrm{BMW}_{p_{M}}^{k}(M)^{2}k^{2/p_{M}-1}}{\binom{N}{k}}
\sum_{\substack{S\subseteq[N]\\|S|=k}}
\sum_{i\in S}\mathbb{E}_{\varepsilon}d_{M}(f(\varepsilon),f(\varepsilon^{(i)}))^{2}\\
&=\frac{\mathrm{BMW}_{p_{M}}^{k}(M)^{2}k^{2/p_{M}-1}}{\binom{N}{k}}
\sum_{i=1}^{N}
\sum_{\substack{S\subseteq[N]\\|S|=k,\ i\in S}}
\mathbb{E}_{\varepsilon}d_{M}(f(\varepsilon),f(\varepsilon^{(i)}))^{2}.
\end{aligned}$$

Notice that every fixed $i\in[N]$ belongs to exactly $\binom{N-1}{k-1}$ subsets of $[N]$ of cardinality $k$. Consequently,

$$\begin{aligned}
\mathbb{E}[W^{2}\mid |A|=k]
&\le\mathrm{BMW}_{p_{M}}^{k}(M)^{2}k^{2/p_{M}-1}
\frac{\binom{N-1}{k-1}}{\binom{N}{k}}
\sum_{i=1}^{N}\mathbb{E}_{\varepsilon}d_{M}(f(\varepsilon),f(\varepsilon^{(i)}))^{2}\\
&=\mathrm{BMW}_{p_{M}}^{k}(M)^{2}k^{2/p_{M}-1}
\frac{k}{N}N\\
&=\mathrm{BMW}_{p_{M}}^{k}(M)^{2}k^{2/p_{M}}.
\end{aligned}$$

Since $W=0$ whenever $|A|=0$, by the law of total expectation, we obtain

$$\begin{aligned}
\mathbb{E}W^{2}
&=\sum_{k=1}^{N}\mathbb{E}[W^{2}\mid |A|=k]\mathbb{P}(|A|=k)\\
&\le\sum_{k=1}^{N}\mathrm{BMW}_{p_{M}}^{k}(M)^{2}k^{2/p_{M}}\mathbb{P}(|A|=k).
\end{aligned}$$

Fix $\delta>0$. Since $C=\limsup_{k\to\infty}\mathrm{BMW}_{p_{M}}^{k}(M)$, there exists $k_{0}\in\mathbb{N}$ such that

$$\mathrm{BMW}_{p_{M}}^{k}(M)\le C+\delta$$

for every $k\ge k_{0}$. Consequently, for every $N\ge k_{0}$, we have

$$\begin{aligned}
\mathbb{E}W^{2}
&\le\sum_{k=1}^{k_{0}-1}\mathrm{BMW}_{p_{M}}^{k}(M)^{2}k^{2/p_{M}}\mathbb{P}(|A|=k)\\
&\quad+\sum_{k=k_{0}}^{N}\mathrm{BMW}_{p_{M}}^{k}(M)^{2}k^{2/p_{M}}\mathbb{P}(|A|=k).
\end{aligned}$$

We estimate these two sums separately. Since $\mathrm{BMW}_{p_{M}}^{k}(M)\le\mathrm{BMW}_{p_{M}}(M)$ for every $k\ge1$, we have

$$\begin{aligned}
\sum_{k=1}^{k_{0}-1}\mathrm{BMW}_{p_{M}}^{k}(M)^{2}k^{2/p_{M}}\mathbb{P}(|A|=k)
&\le\mathrm{BMW}_{p_{M}}(M)^{2}k_{0}^{2/p_{M}}
\sum_{k=1}^{k_{0}-1}\mathbb{P}(|A|=k)\\
&\le\mathrm{BMW}_{p_{M}}(M)^{2}k_{0}^{2/p_{M}}.
\end{aligned}$$

On the other hand, by our choice of $k_{0}$, we obtain

$$\begin{aligned}
\sum_{k=k_{0}}^{N}\mathrm{BMW}_{p_{M}}^{k}(M)^{2}k^{2/p_{M}}\mathbb{P}(|A|=k)
&\le(C+\delta)^{2}\sum_{k=k_{0}}^{N}k^{2/p_{M}}\mathbb{P}(|A|=k)\\
&\le(C+\delta)^{2}\sum_{k=0}^{N}k^{2/p_{M}}\mathbb{P}(|A|=k)\\
&=(C+\delta)^{2}\mathbb{E}|A|^{2/p_{M}}.
\end{aligned}$$

Combining these two estimates, we obtain

$$\mathbb{E}W^{2}\le\mathrm{BMW}_{p_{M}}(M)^{2}k_{0}^{2/p_{M}}
+(C+\delta)^{2}\mathbb{E}|A|^{2/p_{M}}.$$

Since $p_{M}\ge 1$, the function $t\mapsto t^{1/p_{M}}$ is concave on $[0,\infty)$. Therefore, by Jensen's inequality,

$$\mathbb{E}|A|^{2/p_{M}}\le (\mathbb{E}|A|^{2})^{1/p_{M}}.$$

Since $|A|\sim\operatorname{Bin}(N,\theta)$, we have $\mathbb{E}|A|=N\theta$ and $\operatorname{Var}(|A|)=N\theta(1-\theta)$. Thus,

$$\mathbb{E}|A|^{2}=\operatorname{Var}(|A|)+(\mathbb{E}|A|)^{2}
=N\theta(1-\theta)+(N\theta)^{2}.$$

Combining these estimates, we obtain

$$\begin{aligned}
\mathbb{E}|A|^{2/p_{M}}
&\le (N\theta(1-\theta)+(N\theta)^{2})^{1/p_{M}}\\
&=(N\theta)^{2/p_{M}}\left(1+\frac{1-\theta}{N\theta}\right)^{1/p_{M}}.
\end{aligned}$$

Substituting this estimate into the upper bound for $\mathbb{E}W^{2}$ and dividing by $(N\theta)^{2/p_{M}}$, we obtain

$$\frac{\mathbb{E}W^{2}}{(N\theta)^{2/p_{M}}}
\le\mathrm{BMW}_{p_{M}}(M)^{2}
\left(\frac{k_{0}}{N\theta}\right)^{2/p_{M}}
+(C+\delta)^{2}\left(1+\frac{1-\theta}{N\theta}\right)^{1/p_{M}}.$$

For each fixed $0<\theta<1$, the right-hand side is independent of $f$ and tends to $(C+\delta)^{2}$ as $N\to\infty$. Thus, for every $\epsilon>0$, taking $0<\delta<\epsilon$, we obtain

$$(\mathbb{E}W^{2})^{1/2}\le (C+\epsilon)(N\theta)^{1/p_{M}}$$

for all sufficiently large $N$, uniformly over all normalized maps $f$.

To relate this estimate to $Q_{p_{M}}^{d}$, let $u,v$ differ in $r\ge 1$ coordinates. Taking $\theta=r/L$ gives

$$(N\theta)^{1/p_{M}}=\left(\frac{N}{L}\right)^{1/p_{M}}\|u-v\|_{p_{M}},$$

so the scale factor is independent of the pair. To use \eqref{equation 4.1} for the lower bound, we need $m=L/r$ to be an integer for every $1\le r\le d$.

Fix $0<\epsilon<1/4$. Since $C\ge 1$, we have $\epsilon C>0$. By the definition of the limit superior, there is an integer $k_{0}$ such that

$$\mathrm{BMW}_{p_{M}}^{k}(M)\le (1+\epsilon)C$$

for every $k\ge k_{0}$. Choose $L>d$ divisible by $1,\ldots,d$ and sufficiently large that $L\ge dk_{0}$. For every $1\le r\le d$, we have $L/r\in\mathbb{N}$ and

$$\frac{L}{r}\ge\frac{L}{d}\ge k_{0}.$$

Consequently,

$$\mathrm{BMW}_{p_{M}}^{L/r}(M)\le(1+\epsilon)C$$

for every $1\le r\le d$. By the definition of the limit superior, there are arbitrarily large integers $N$ such that

$$\mathrm{BMW}_{p_{M}}^{N}(M)>(1-\epsilon)C.$$

For each such $N$, the definition of $\mathrm{BMW}_{p_{M}}^{N}(M)$ gives a nonconstant map $f:\{0,1\}^{N}\to M$ such that

$$\mathbb{E}_{\varepsilon}d_{M}(f(\varepsilon),f(\overline{\varepsilon}))^{2}
>(1-\epsilon)^{2}C^{2}N^{2/p_{M}-1}
\sum_{i=1}^{N}\mathbb{E}_{\varepsilon}d_{M}(f(\varepsilon),f(\varepsilon^{(i)}))^{2}.$$

Rescaling as above, we obtain

$$\mathbb{E}_{\varepsilon}d_{M}(f(\varepsilon),f(\overline{\varepsilon}))^{2}
>(1-\epsilon)^{2}C^{2}N^{2/p_{M}},$$

and hence

$$\left(\mathbb{E}_{\varepsilon}d_{M}(f(\varepsilon),f(\overline{\varepsilon}))^{2}\right)^{1/2}
>(1-\epsilon)CN^{1/p_{M}}.$$

By \eqref{equation 4.1}, we have

$$\mathbb{E}_{\varepsilon}d_{M}(f(\varepsilon),f(\overline{\varepsilon}))^{2}
\le\mathrm{BMW}_{p_{M}}^{m}(M)^{2}m^{2/p_{M}}\mathbb{E}W^{2}$$

where $\theta=1/m$. For each $1\le r\le d$, take $m=L/r$, so that $\theta=r/L$. Then

$$\begin{aligned}
(\mathbb{E}W^{2})^{1/2}
&\ge\frac{\left(\mathbb{E}_{\varepsilon}d_{M}(f(\varepsilon),f(\overline{\varepsilon}))^{2}\right)^{1/2}}
{\mathrm{BMW}_{p_{M}}^{L/r}(M)(L/r)^{1/p_{M}}}\\
&\ge\frac{(1-\epsilon)CN^{1/p_{M}}}{(1+\epsilon)C(L/r)^{1/p_{M}}}\\
&=\frac{1-\epsilon}{1+\epsilon}\left(\frac{Nr}{L}\right)^{1/p_{M}}\\
&\ge (1-2\epsilon)\left(\frac{Nr}{L}\right)^{1/p_{M}}.
\end{aligned}$$

There are only $d$ values of $\theta=r/L$. Thus, for all sufficiently large $N$ in the chosen sequence, the upper and lower bounds hold simultaneously, giving

$$(1-2\epsilon)\left(\frac{Nr}{L}\right)^{1/p_{M}}
\le (\mathbb{E}W^{2})^{1/2}
\le (C+\epsilon)\left(\frac{Nr}{L}\right)^{1/p_{M}}$$

for every $1\le r\le d$, where the law of $W$ corresponds to $\theta=r/L$.

We now use a single random map for all pairs of vertices. Take $m=L$ in the definition of $g$, so that $J_{1},\ldots,J_{N}$ are uniform on $\{1,\ldots,L\}$ and

$$g(u)=f(x_{1}+u_{J_{1}},\ldots,x_{N}+u_{J_{N}}).$$

Since $L>d$, define $G:\{0,1\}^{d}\to M$ by

$$G(u)=g(u_{1},\ldots,u_{d},0,\ldots,0).$$

Identify each vertex of $\{0,1\}^{d}$ with its extension by zeros to $\{0,1\}^{L}$. Fix distinct vertices $u,v\in\{0,1\}^{d}$ and put $S=\{j\in[d]:u_{j}\ne v_{j}\}$ and $r=\|u-v\|_{1}=|S|$. For every $1\le i\le N$, we have

$$\begin{aligned}
\mathbb{P}(x_{i}+u_{J_{i}}\neq x_{i}+v_{J_{i}})
&=\mathbb{P}(u_{J_{i}}\neq v_{J_{i}})\\
&=\mathbb{P}(J_{i}\in S)=\frac{|S|}{L}=\frac{r}{L}.
\end{aligned}$$

Put

$$\varepsilon=(x_{1}+u_{J_{1}},\ldots,x_{N}+u_{J_{N}}),\qquad
\eta=(x_{1}+v_{J_{1}},\ldots,x_{N}+v_{J_{N}}).$$

For each fixed $J$, the conditional distribution of $\varepsilon$ is uniform on $\{0,1\}^{N}$. Hence $\varepsilon$ is independent of $J$. Since the events $\{J_{i}\in S\}$ are independent, $\eta$ is obtained from $\varepsilon$ by flipping each coordinate independently with probability $r/L$. Consequently,

$$d_{M}(G(u),G(v))=d_{M}(f(\varepsilon),f(\eta))=W$$

with $\theta=r/L$. Using the preceding estimates and the fact that $r=\|u-v\|_{p_{M}}^{p_{M}}$, we obtain

$$(1-2\epsilon)\left(\frac{N}{L}\right)^{1/p_{M}}\|u-v\|_{p_{M}}
\le \left(\mathbb{E}_{x,J}d_{M}(G(u),G(v))^{2}\right)^{1/2}
\le (C+\epsilon)\left(\frac{N}{L}\right)^{1/p_{M}}\|u-v\|_{p_{M}}.$$

We now pass from these estimates to a single realization $G_{0}$. Since $d$ is fixed, we can sum the squared deviations over all pairs. The resulting error in each distance is of order at most $\sqrt{N}$, which is negligible compared with $(N/L)^{1/p_{M}}$ since $p_{M}<2$.

The variance estimate proved above gives

$$\mathbb{E}_{x,J}\left|d_{M}(G(u),G(v))
-\left(\mathbb{E}_{x,J}d_{M}(G(u),G(v))^{2}\right)^{1/2}\right|^{2}\le 2N.$$

Summing over the unordered pairs of distinct vertices of $\{0,1\}^{d}$, we obtain

$$\mathbb{E}_{x,J}\sum_{\{u,v\}}\left|d_{M}(G(u),G(v))
-\left(\mathbb{E}_{x,J}d_{M}(G(u),G(v))^{2}\right)^{1/2}\right|^{2}
\le 2N\binom{2^{d}}{2}<4^{d}N.$$

Therefore, there exists a realization $G_{0}$ of $G$ such that

$$\sum_{\{u,v\}}\left|d_{M}(G_{0}(u),G_{0}(v))
-\left(\mathbb{E}_{x,J}d_{M}(G(u),G(v))^{2}\right)^{1/2}\right|^{2}<4^{d}N.$$

Since each summand is nonnegative, for each pair of distinct vertices we have

$$\left|d_{M}(G_{0}(u),G_{0}(v))
-\left(\mathbb{E}_{x,J}d_{M}(G(u),G(v))^{2}\right)^{1/2}\right|^{2}<4^{d}N.$$

Taking square roots, we obtain

$$\left|d_{M}(G_{0}(u),G_{0}(v))
-\left(\mathbb{E}_{x,J}d_{M}(G(u),G(v))^{2}\right)^{1/2}\right|<2^{d}N^{1/2}$$

for every $u,v\in\{0,1\}^{d}$, the case $u=v$ being immediate. Thus,

$$\left(\mathbb{E}_{x,J}d_{M}(G(u),G(v))^{2}\right)^{1/2}-2^{d}N^{1/2}
<d_{M}(G_{0}(u),G_{0}(v))
<\left(\mathbb{E}_{x,J}d_{M}(G(u),G(v))^{2}\right)^{1/2}+2^{d}N^{1/2}.$$

In particular,

$$d_{M}(G_{0}(u),G_{0}(v))\le (C+\epsilon)\left(\frac{N}{L}\right)^{1/p_{M}}\|u-v\|_{p_{M}}+2^{d}N^{1/2}.$$

Since $p_{M}<2$ and $d$ and $L$ are fixed,

$$\frac{2^{d}N^{1/2}}{(N/L)^{1/p_{M}}}
=2^{d}L^{1/p_{M}}N^{1/2-1/p_{M}}\longrightarrow 0$$

as $N\to\infty$. We may therefore take $N$ sufficiently large in the chosen sequence that

$$2^{d}N^{1/2}\le \epsilon\left(\frac{N}{L}\right)^{1/p_{M}}.$$

Since $\|u-v\|_{p_{M}}\ge 1$ whenever $u\ne v$, we obtain

$$d_{M}(G_{0}(u),G_{0}(v))\le (C+2\epsilon)\left(\frac{N}{L}\right)^{1/p_{M}}\|u-v\|_{p_{M}}.$$

Similarly, the lower bound gives

$$d_{M}(G_{0}(u),G_{0}(v))\ge (1-3\epsilon)\left(\frac{N}{L}\right)^{1/p_{M}}\|u-v\|_{p_{M}}.$$

Thus, for every $u,v\in\{0,1\}^{d}$, we have

$$(1-3\epsilon)\left(\frac{N}{L}\right)^{1/p_{M}}\|u-v\|_{p_{M}}
\le d_{M}(G_{0}(u),G_{0}(v))
\le (C+2\epsilon)\left(\frac{N}{L}\right)^{1/p_{M}}\|u-v\|_{p_{M}}.$$

Set

$$s_{\epsilon}=(1-3\epsilon)\left(\frac{N}{L}\right)^{1/p_{M}},
\quad D_{\epsilon}=\frac{C+2\epsilon}{1-3\epsilon}.$$

Then $s_{\epsilon}>0$, and the preceding inequalities show that $G_{0}$ is a bi-Lipschitz embedding of $Q_{p_{M}}^{d}$ into $M$ with scale $s_{\epsilon}$ in the rescaled metric and distortion at most $D_{\epsilon}$. The distortion is unchanged when we return to the original metric. Since $D_{\epsilon}$ tends to $C$, this gives the desired embedding for every $D>C$ by taking $\epsilon$ sufficiently small. Consequently,

$$c_{M}(Q_{p_{M}}^{d})\le D_{\epsilon}
=\frac{C+2\epsilon}{1-3\epsilon}.$$

Letting $\epsilon\to0$, we obtain

$$c_{M}(Q_{p_{M}}^{d})\le C.$$

Since $d\ge1$ was arbitrary, taking the supremum over $d$, we conclude that

$$\sup_{d\ge1}c_{M}(Q_{p_{M}}^{d})
\le C=\limsup_{n\to\infty}\mathrm{BMW}_{p_{M}}^{n}(M)
\le\mathrm{BMW}_{p_{M}}(M).$$

This completes the proof.
\end{proof}

We next turn to the converse question. Assuming that the cubes $Q_{p}^{n}$ embed uniformly into $M$, we will construct a subset $Y\subseteq M$ with $p_{Y}=p$ and control $\mathrm{BMW}_{p}(Y)$ by the uniform distortion. For this purpose we use the following result.

\begin{lemma}[Bourgain--Milman--Wolfson, {\cite[Theorem~6.6]{BMW}}]\label{lemma 4.5}
Let $1\le p<q<\infty$. For every integer $k\ge 1$ and every $\epsilon>0$, there exist an integer $L$ and an embedding $F:Q_{q}^{k}\to Q_{p}^{L}$ with distortion at most $1+\epsilon$ such that $F(0)=0$.
\end{lemma}

The condition $F(0)=0$ can always be arranged by translating the image by $F(0)$ modulo $2$.

Denote by $\binom{\mathbb{N}}{2}$ the collection of all unordered pairs of distinct natural numbers, that is,

$$\binom{\mathbb{N}}{2}=\{\{n,m\}:n,m\in\mathbb{N},\ n\ne m\}.$$

We shall also use the following special case of the infinite Ramsey theorem (see \cite[Theorem 9.1.2]{Diestel}).

\begin{theorem}\label{theorem 4.6}
Let $r\in\mathbb{N}$. For every function

$$c:\binom{\mathbb{N}}{2}\to\{1,\ldots,r\},$$

there exist an infinite subset $A\subseteq\mathbb{N}$ and $j_{0}\in\{1,\ldots,r\}$ such that

$$c(\{n,m\})=j_{0}$$

for every distinct $n,m\in A$.
\end{theorem}

The next lemma allows us to choose copies of prescribed subsets of the cubes in $M$ so that the distances between different copies are controlled by their radii.

\begin{lemma}\label{lemma 4.7}
Let $M$ be a metric space, let $1<p<2$, and suppose that $C=\sup_{n\ge 1}c_{M}(Q_{p}^{n})<\infty$. For every $k\ge 1$, let $m_{k}\in\mathbb{N}$ and let $P_{k}$ be a nonempty subset of $Q_{p}^{m_{k}}$.

Then, for every sequence of positive numbers $(\epsilon_{k})_{k\ge1}$ and every $0<\delta<1$, there exist pairwise disjoint finite subsets $A_{k}\subseteq M$ and positive numbers $r_{k}$ satisfying the following properties.

\begin{enumerate}[label=\textup{(\arabic*)}]
\item\label{lemma 4.7 (1)} For every $k\ge1$, there exists a bi-Lipschitz embedding of $P_{k}$ onto $A_{k}$ with distortion at most $C+\epsilon_{k}$.

\item\label{lemma 4.7 (2)} For every $k\ge1$,

$$\operatorname{diam}(A_{k})\le\delta r_{k}.$$

\item\label{lemma 4.7 (3)} For every $i\ne j$, $x\in A_{i}$ and $y\in A_{j}$, we have

$$(1-\delta)\max\{r_{i},r_{j}\}\le d_{M}(x,y)\le(1+\delta)\max\{r_{i},r_{j}\}.$$
\end{enumerate}

Moreover, the union $\bigcup_{k=1}^{\infty}A_{k}$, possibly together with one additional point, is closed in $M$ and has at most one accumulation point. If an additional point $z\in M$ is needed, then \ref{lemma 4.7 (2)} and \ref{lemma 4.7 (3)} remain valid upon setting $A_{0}=\{z\}$ and $r_{0}=0$.
\end{lemma}

\begin{proof}
Since $c_{M}(Q_{p}^{n})\le C$ for every $n\ge 1$, by the definition of the infimum there exist a map $f_{n}:Q_{p}^{n}\to M$ and $s_{n}>0$ such that

$$s_{n}\|x-y\|_{p}\le d_{M}(f_{n}(x),f_{n}(y))
\le \left(C+\frac{1}{n}\right)s_{n}\|x-y\|_{p}$$

for every $x,y\in Q_{p}^{n}$.

Fix $k\ge 1$. Translating $P_{k}$ by one of its vertices modulo $2$ preserves all distances, so we may assume that $0\in P_{k}$. For every $n\ge m_{k}$ and every $v\in\{0,1\}^{n}$, define $I_{v}:P_{k}\to Q_{p}^{n}$ by

$$I_{v}(u)=v+(u_{1},\ldots,u_{m_{k}},0,\ldots,0),\quad u\in P_{k},$$

where addition is taken modulo $2$. Notice that $I_{v}(0)=v$ and, for every $u,w\in P_{k}$,

$$\|I_{v}(u)-I_{v}(w)\|_{p}=\|u-w\|_{p}.$$

Thus $I_{v}$ is an isometric embedding of $P_{k}$ into $Q_{p}^{n}$. Consequently,

$$s_{n}\|u-w\|_{p}\le d_{M}\left(f_{n}(I_{v}(u)),f_{n}(I_{v}(w))\right)
\le s_{n}\left(C+\frac{1}{n}\right)\|u-w\|_{p}.$$

For each $k\ge 1$, we will choose an integer $n_{k}\ge m_{k}$ and a vertex $v_{k}\in\{0,1\}^{n_{k}}$ and put

$$A_{k}=f_{n_{k}}(I_{v_{k}}(P_{k})).$$

Since $0\in P_{k}$ and $I_{v_{k}}(0)=v_{k}$, we have $f_{n_{k}}(v_{k})\in A_{k}$. Moreover, since $\operatorname{diam}(P_{k})\le m_{k}^{1/p}$, the preceding inequality gives

$$\operatorname{diam}(A_{k})\le (C+1)s_{n_{k}}m_{k}^{1/p}.$$

It therefore suffices to choose a strictly increasing sequence $(n_{k})_{k\ge 1}$, vertices $v_{k}\in\{0,1\}^{n_{k}}$ and radii $r_{k}>0$ such that

$$n_{k}\ge\max\left\{m_{k},\frac{1}{\epsilon_{k}}\right\},\qquad
(C+1)s_{n_{k}}m_{k}^{1/p}\le\frac{\delta}{3}r_{k}$$

for every $k\ge 1$, and to verify property~\ref{lemma 4.7 (3)} and the assertion about the union for these choices.

Either there exists $a>0$ such that $s_{n}\ge a$ for infinitely many $n$, or $s_{n}\to0$ as $n\to\infty$.

\noindent\textbf{Case 1.} Suppose that $s_{n}\ge a>0$ for infinitely many $n$. Restrict attention to these indices and fix $z\in M$. By the triangle inequality,

$$\begin{aligned}
s_{n}n^{1/p}
&=s_{n}\|0-\overline{0}\|_{p}
\le d_{M}(f_{n}(0),f_{n}(\overline{0}))\\
&\le d_{M}(f_{n}(0),z)+d_{M}(f_{n}(\overline{0}),z).
\end{aligned}$$

Consequently, there exists $w_{n}\in\{0,\overline{0}\}$ such that

$$d_{M}(f_{n}(w_{n}),z)\ge \frac{1}{2}s_{n}n^{1/p}.$$

Since $s_{n}\ge a$, we obtain

$$d_{M}(f_{n}(w_{n}),z)\ge \frac{1}{2}an^{1/p}\to \infty$$

and

$$\frac{d_{M}(f_{n}(w_{n}),z)}{s_{n}}\ge \frac{1}{2}n^{1/p}\to \infty$$

as $n\to\infty$ along these indices.

The first limit allows us to make the next radius arbitrarily large, and the second allows us to control the diameter relative to that radius. We may therefore choose a strictly increasing sequence $(n_{k})_{k\ge 1}$ among these indices such that, setting

$$v_{k}=w_{n_{k}},\quad r_{k}=d_{M}(f_{n_{k}}(v_{k}),z),$$

we have

$$n_{k}\ge \max \left\{m_{k},\frac{1}{\epsilon_{k}}\right\},\quad
(C+1)s_{n_{k}}m_{k}^{1/p}\le \frac{\delta}{3}r_{k}$$

and

$$r_{k+1}\ge \frac{3}{\delta}r_{k},\quad k\ge 1.$$

\noindent\textbf{Case 2.} Suppose that $s_{n}\to0$ as $n\to\infty$. If the sequence $(f_{n}(0))_{n\ge 1}$ is unbounded, fix $z\in M$ and pass to a subsequence along which

$$d_{M}(f_{n}(0),z)\to \infty.$$

Since $s_{n}\to 0$, we also have

$$\frac{d_{M}(f_{n}(0),z)}{s_{n}}\to\infty.$$

Taking $w_{n}=0$ along this subsequence, we may proceed exactly as in Case~1.

It remains to consider the case in which $(f_{n}(0))_{n\ge 1}$ is bounded.

\noindent\textbf{Subcase 2.1.} Suppose that $(f_{n}(0))_{n\ge 1}$ is totally bounded. Passing to a subsequence, we may assume that $(f_{n}(0))_{n\ge 1}$ is Cauchy. Let $\widehat{M}$ denote the completion of $M$ and let $z\in\widehat{M}$ be such that $f_{n}(0)\to z$. We claim that we can choose $w_{n}\in\{0,1\}^{n}$ such that

$$d_{\widehat{M}}(f_{n}(w_{n}),z)\to 0
\quad\text{and}\quad
\frac{d_{\widehat{M}}(f_{n}(w_{n}),z)}{s_{n}}\to\infty.$$

Indeed, put

$$L_{n}=\min\left\{\frac{n^{1/p}}{4},\frac{1}{\sqrt{s_{n}}}\right\}.$$

Since $s_{n}\to 0$, we have $L_{n}\to\infty$ and

$$0<L_{n}s_{n}\le \sqrt{s_{n}}\to 0$$

as $n\to\infty$. Fix $n\ge 1$. If

$$d_{\widehat{M}}(f_{n}(0),z)\ge L_{n}s_{n},$$

take $w_{n}=0$. Otherwise, by the triangle inequality,

$$\begin{aligned}
d_{\widehat{M}}(f_{n}(\overline{0}),z)
&\ge d_{M}(f_{n}(0),f_{n}(\overline{0}))-d_{\widehat{M}}(f_{n}(0),z)\\
&\ge s_{n}n^{1/p}-L_{n}s_{n}\\
&\ge 4L_{n}s_{n}-L_{n}s_{n}=3L_{n}s_{n}.
\end{aligned}$$

For every $0\le j\le n$, put

$$u_{j}=(\underbrace{1,\ldots,1}_{j},\underbrace{0,\ldots,0}_{n-j}).$$

We have $u_{0}=0$, $u_{n}=\overline{0}$ and $\|u_{j}-u_{j-1}\|_{p}=1$ for every $1\le j\le n$. Thus, by the upper bound for $f_{n}$,

$$d_{M}(f_{n}(u_{j}),f_{n}(u_{j-1}))
\le \left(C+\frac{1}{n}\right)s_{n}.$$

Choose the smallest $1\le j\le n$ such that

$$d_{\widehat{M}}(f_{n}(u_{j}),z)\ge L_{n}s_{n}.$$

Such a $j$ exists since $d_{\widehat{M}}(f_{n}(u_{n}),z)\ge 3L_{n}s_{n}$. Set $w_{n}=u_{j}$. By minimality, $d_{\widehat{M}}(f_{n}(u_{j-1}),z)<L_{n}s_{n}$. Consequently, by the triangle inequality,

$$\begin{aligned}
L_{n}s_{n}
&\le d_{\widehat{M}}(f_{n}(u_{j}),z)\\
&\le d_{M}(f_{n}(u_{j}),f_{n}(u_{j-1}))
+d_{\widehat{M}}(f_{n}(u_{j-1}),z)\\
&\le (C+1)s_{n}+L_{n}s_{n}.
\end{aligned}$$

Thus, in either case,

$$L_{n}s_{n}\le d_{\widehat{M}}(f_{n}(w_{n}),z)
\le\max\{d_{\widehat{M}}(f_{n}(0),z),(C+1)s_{n}+L_{n}s_{n}\}.$$

Since $f_{n}(0)\to z$, $s_{n}\to0$ and $L_{n}s_{n}\to0$, it follows that $d_{\widehat{M}}(f_{n}(w_{n}),z)\to0$. Moreover,

$$\frac{d_{\widehat{M}}(f_{n}(w_{n}),z)}{s_{n}}
\ge L_{n}\to\infty.$$

This proves the claim. We may therefore choose inductively a strictly increasing sequence $(n_{k})_{k\ge 1}$ such that, setting

$$v_{k}=w_{n_{k}},\qquad
r_{k}=d_{\widehat{M}}(f_{n_{k}}(v_{k}),z),$$

we have

$$n_{k}\ge \max \left\{m_{k},\frac{1}{\epsilon_{k}}\right\},\quad
(C+1)s_{n_{k}}m_{k}^{1/p}\le \frac{\delta}{3}r_{k}$$

and

$$r_{k+1}\le \frac{\delta}{3}r_{k},\quad k\ge 1.$$

\noindent\textbf{Subcase 2.2.} Suppose that $(f_{n}(0))_{n\ge 1}$ is not totally bounded. Then there exists $\epsilon>0$ such that the range of the sequence cannot be covered by finitely many balls of radius $\epsilon$. Set $n_{1}=1$. Having chosen $n_{1}<\cdots<n_{k}$, since

$$\{f_{n}(0):n\ge1\}\nsubseteq\bigcup_{i=1}^{n_{k}}B(f_{i}(0),\epsilon),$$

we may choose $n_{k+1}$ such that

$$f_{n_{k+1}}(0)\notin\bigcup_{i=1}^{n_{k}}B(f_{i}(0),\epsilon).$$

Notice that $n_{k+1}>n_{k}$, since $f_{i}(0)\in B(f_{i}(0),\epsilon)$ for every $1\le i\le n_{k}$. Consequently,

$$d_{M}(f_{n_{i}}(0),f_{n_{j}}(0))\ge\epsilon$$

whenever $i\ne j$. Since the sequence is bounded, there exists $L>0$ such that

$$\epsilon\le d_{M}(f_{n_{i}}(0),f_{n_{j}}(0))\le L$$

whenever $i\ne j$. Put

$$a_{j}=\epsilon\left(1+\frac{\delta}{3}\right)^{j-1},\qquad j\ge1.$$

Since $a_{j}\to\infty$ as $j\to\infty$, there exists $N\in\mathbb{N}$ such that $a_{N+1}>L$. Consequently,

$$[\epsilon,L]\subseteq\bigcup_{j=1}^{N}[a_{j},a_{j+1}).$$

For every pair of distinct indices $n,m\in\{n_{k}:k\ge1\}$, define $c(\{n,m\})=j$ whenever

$$a_{j}\le d_{M}(f_{n}(0),f_{m}(0))<a_{j+1}.$$

Applying Theorem~\ref{theorem 4.6} to this infinite set of indices, we obtain an infinite subset $A\subseteq\{n_{k}:k\ge 1\}$ and $1\le j_{0}\le N$ such that

$$c(\{n,m\})=j_{0}$$

for all distinct $n,m\in A$. Thus, setting $R=a_{j_{0}}$, we obtain

$$R\le d_{M}(f_{n}(0),f_{m}(0))
<\left(1+\frac{\delta}{3}\right)R$$

for all distinct $n,m\in A$.

Since $s_{n}\to0$ and $A$ is infinite, we may now choose inductively a strictly increasing sequence $(n_{k})_{k\ge 1}$ in $A$ such that

$$n_{k}\ge\max\left\{m_{k},\frac{1}{\epsilon_{k}}\right\},\qquad
(C+1)s_{n_{k}}m_{k}^{1/p}\le\frac{\delta}{3}R$$

for every $k\ge1$. Set

$$v_{k}=0,\qquad r_{k}=R$$

for every $k\ge1$. This completes the construction in all cases.

We now verify that the sets $A_{k}$ satisfy properties~\ref{lemma 4.7 (1)}--\ref{lemma 4.7 (3)}.

\ref{lemma 4.7 (1)} Since $1/n_{k}\le \epsilon_{k}$, by the preceding argument, the composition $f_{n_{k}}\circ I_{v_{k}}$ is a bi-Lipschitz embedding of $P_{k}$ onto $A_{k}$ with distortion at most

$$C+\frac{1}{n_{k}}\le C+\epsilon_{k}.$$

\ref{lemma 4.7 (2)} By construction, for every $k\ge 1$,

$$\operatorname{diam}(A_{k})\le (C+1)s_{n_{k}}m_{k}^{1/p}
\le \frac{\delta}{3}r_{k}\le \delta r_{k}.$$

\ref{lemma 4.7 (3)} Fix $i\ne j$, $x\in A_{i}$ and $y\in A_{j}$. Without loss of generality, assume that $i>j$. If the sequence $(r_{k})_{k\ge1}$ is strictly increasing, then by construction,

$$r_{j}\le r_{i-1}\le\frac{\delta}{3}r_{i}.$$

Similarly, if the sequence $(r_{k})_{k\ge1}$ is strictly decreasing, then

$$r_{i}\le r_{j+1}\le\frac{\delta}{3}r_{j}.$$

Consequently, in either case,

$$\min\{r_{i},r_{j}\}\le\frac{\delta}{3}\max\{r_{i},r_{j}\}.$$

In the increasing and decreasing cases, identifying $M$ with its image in its completion, we have

$$r_{k}=d_{\widehat{M}}(f_{n_{k}}(v_{k}),z)$$

for some fixed $z\in\widehat{M}$. Thus, by the triangle inequality and the reverse triangle inequality,

$$|r_{i}-r_{j}|\le d_{M}(f_{n_{i}}(v_{i}),f_{n_{j}}(v_{j}))
\le r_{i}+r_{j}.$$

Since

$$|r_{i}-r_{j}|=\max\{r_{i},r_{j}\}-\min\{r_{i},r_{j}\}$$

and

$$r_{i}+r_{j}=\max\{r_{i},r_{j}\}+\min\{r_{i},r_{j}\},$$

we obtain

$$\begin{aligned}
\max\{r_{i},r_{j}\}-\min\{r_{i},r_{j}\}
&\le d_{M}(f_{n_{i}}(v_{i}),f_{n_{j}}(v_{j}))\\
&\le\max\{r_{i},r_{j}\}+\min\{r_{i},r_{j}\}.
\end{aligned}$$

Subtracting $\max\{r_{i},r_{j}\}$ from all three sides of the preceding inequality, we obtain

$$\begin{aligned}
-\min\{r_{i},r_{j}\}
&\le d_{M}(f_{n_{i}}(v_{i}),f_{n_{j}}(v_{j}))-\max\{r_{i},r_{j}\}\\
&\le\min\{r_{i},r_{j}\}.
\end{aligned}$$

Consequently,

$$\begin{aligned}
\left|d_{M}(f_{n_{i}}(v_{i}),f_{n_{j}}(v_{j}))-\max\{r_{i},r_{j}\}\right|
&\le\min\{r_{i},r_{j}\}\\
&\le\frac{\delta}{3}\max\{r_{i},r_{j}\}.
\end{aligned}$$

In the remaining case, $r_{k}=R$ and $v_{k}=0$ for every $k\ge 1$. By the choice of the infinite set $A$ in Subcase~2.2,

$$R\le d_{M}(f_{n_{i}}(0),f_{n_{j}}(0))
<\left(1+\frac{\delta}{3}\right)R,$$

which implies that

$$\left|d_{M}(f_{n_{i}}(0),f_{n_{j}}(0))-R\right|
\le\frac{\delta}{3}R.$$

Thus, in all cases,

$$\left|d_{M}(f_{n_{i}}(v_{i}),f_{n_{j}}(v_{j}))-\max\{r_{i},r_{j}\}\right|
\le\frac{\delta}{3}\max\{r_{i},r_{j}\}.$$

Since $0\in P_{k}$ and $I_{v_{k}}(0)=v_{k}$, we have $f_{n_{k}}(v_{k})\in A_{k}$ for every $k\ge1$. Consequently, by the triangle inequality,

$$\begin{aligned}
|d_{M}(x,y)-\max\{r_{i},r_{j}\}|
&\le d_{M}(x,f_{n_{i}}(v_{i}))+d_{M}(y,f_{n_{j}}(v_{j}))\\
&\quad+\left|d_{M}(f_{n_{i}}(v_{i}),f_{n_{j}}(v_{j}))-\max\{r_{i},r_{j}\}\right|\\
&\le\operatorname{diam}(A_{i})+\operatorname{diam}(A_{j})
+\frac{\delta}{3}\max\{r_{i},r_{j}\}\\
&\le\frac{\delta}{3}r_{i}+\frac{\delta}{3}r_{j}
+\frac{\delta}{3}\max\{r_{i},r_{j}\}\\
&\le\delta\max\{r_{i},r_{j}\}.
\end{aligned}$$

Therefore,

$$(1-\delta)\max\{r_{i},r_{j}\}\le d_{M}(x,y)
\le(1+\delta)\max\{r_{i},r_{j}\}.$$

This establishes property~\ref{lemma 4.7 (3)}.

It remains to establish the final assertion of the lemma. By property~\ref{lemma 4.7 (3)}, for every $i\ne j$, $x\in A_{i}$ and $y\in A_{j}$, we have

$$d_{M}(x,y)\ge(1-\delta)\max\{r_{i},r_{j}\}>0.$$

Consequently, the sets $A_{k}$ are pairwise disjoint. Moreover, since each $P_{k}$ is finite, so is $A_{k}$. Thus, the union

$$Y=\bigcup_{k=1}^{\infty}A_{k}$$

is countable.

Suppose first that the sequence $(r_{k})_{k\ge1}$ is increasing or constant. Then, by property~\ref{lemma 4.7 (3)},

$$d_{M}(x,y)\ge(1-\delta)\max\{r_{i},r_{j}\}
\ge(1-\delta)r_{1}>0$$

for every $i\ne j$, $x\in A_{i}$ and $y\in A_{j}$. Consequently, every open ball of radius $\frac{(1-\delta)r_{1}}{2}$ intersects at most one of the sets $A_{k}$. Since each $A_{k}$ is finite, $Y$ has no accumulation points and is therefore closed in $M$.

Suppose now that the sequence $(r_{k})_{k\ge1}$ is strictly decreasing. Recall that in this case, by construction,

$$r_{k}=d_{\widehat{M}}(f_{n_{k}}(v_{k}),z)\to0$$

as $k\to\infty$ for some $z\in\widehat{M}$. Since $f_{n_{k}}(v_{k})\in A_{k}$, for every $x\in A_{k}$, by the reverse triangle inequality,

$$\begin{aligned}
|d_{\widehat{M}}(x,z)-r_{k}|
&\le d_{M}(x,f_{n_{k}}(v_{k}))\\
&\le\operatorname{diam}(A_{k})\\
&\le\frac{\delta}{3}r_{k}.
\end{aligned}$$

Consequently,

$$\left(1-\frac{\delta}{3}\right)r_{k}
\le d_{\widehat{M}}(x,z)
\le\left(1+\frac{\delta}{3}\right)r_{k}.$$

In particular,

$$\sup_{x\in A_{k}}d_{\widehat{M}}(x,z)
\le\left(1+\frac{\delta}{3}\right)r_{k}\to0$$

as $k\to\infty$. Thus, every neighborhood of $z$ contains all but finitely many of the sets $A_{k}$. Since each $A_{k}$ is finite, $z$ is the only possible accumulation point of $Y$ in $\widehat{M}$.

If $z\notin M$, then $Y$ is closed in $M$. Otherwise, $z\notin Y$ by the preceding lower bound, and $Y\cup\{z\}$ is closed in $M$. Setting $A_{0}=\{z\}$ and $r_{0}=0$, property~\ref{lemma 4.7 (2)} holds trivially. Moreover, for every $k\ge1$ and $x\in A_{k}$,

$$(1-\delta)\max\{r_{k},r_{0}\}
\le d_{M}(x,z)
\le(1+\delta)\max\{r_{k},r_{0}\}.$$

Hence, property~\ref{lemma 4.7 (3)} remains valid as well. This completes the proof.
\end{proof}

The next lemma shows that the bounds on the diameters and the distances between the sets allow us to retain their common BMW type constant when passing to the union.

\begin{lemma}\label{lemma 4.8}
For every $1<p<2$, there exists $\delta_{p}\in(0,1)$ such that the following holds.

Let $M$ be a metric space, let $C\ge 1$, and let $0<\delta\le\delta_{p}$. Suppose that $Y=\bigcup_{k=1}^{\infty}A_{k}\subseteq M$, where $(A_{k})_{k\ge1}$ is a sequence of pairwise disjoint nonempty subsets of $M$ satisfying

$$\mathrm{BMW}_{p}(A_{k})\le C,\quad k\ge1.$$

Suppose further that there exist nonnegative numbers $r_{k}$ such that

$$\operatorname{diam}(A_{k})\le\delta r_{k},\quad k\ge1,$$

and

$$(1-\delta)\max\{r_{i},r_{j}\}\le d_{M}(x,y)
\le(1+\delta)\max\{r_{i},r_{j}\}$$

for every $i\ne j$, $x\in A_{i}$ and $y\in A_{j}$. Then

$$\mathrm{BMW}_{p}(Y)\le C.$$
\end{lemma}

\begin{proof}
Fix $n\ge 1$ and a map $f:\{0,1\}^{n}\to Y$. We must show that

\begin{equation}\label{equation 4.2}
\mathbb{E}_{\varepsilon}d_{M}(f(\varepsilon),f(\overline{\varepsilon}))^{2}
\le C^{2}n^{2/p-1}\sum_{j=1}^{n}
\mathbb{E}_{\varepsilon}d_{M}(f(\varepsilon),f(\varepsilon^{(j)}))^{2}.
\end{equation}

If $n=1$, the diagonal is the unique edge, so \eqref{equation 4.2} follows from $C\ge 1$. Henceforth assume that $n\ge 2$.

If the image of $f$ lies in a single $A_{k}$, the claim follows from the hypothesis on $A_{k}$. For a general map, we decompose the squared distance into two terms and prove the required inequality for each with the same coefficient.

For each $k$, fix $a_{k}\in A_{k}$ and define $\pi_{k}:Y\to A_{k}$ by

$$\pi_{k}(x)=\begin{cases}
x,&x\in A_{k},\\
a_{k},&x\notin A_{k}.
\end{cases}$$

For $x,y\in Y$, put

$$I(x,y)=\sum_{k=1}^{\infty}d_{M}(\pi_{k}(x),\pi_{k}(y))^{2},
\qquad V(x,y)=d_{M}(x,y)^{2}-I(x,y).$$

At most two terms in the sum defining $I(x,y)$ are nonzero. More precisely,

$$I(x,y)=\begin{cases}
d_{M}(x,y)^{2},&x,y\in A_{i},\\
d_{M}(x,a_{i})^{2}+d_{M}(a_{j},y)^{2},
&x\in A_{i},\ y\in A_{j},\ i\ne j.
\end{cases}$$

For each $k\ge 1$, the map $\pi_{k}\circ f$ takes values in $A_{k}$. Since $\mathrm{BMW}_{p}(A_{k})\le C$, we have

$$\mathbb{E}_{\varepsilon}d_{M}(\pi_{k}(f(\varepsilon)),\pi_{k}(f(\overline{\varepsilon})))^{2}
\le C^{2}n^{2/p-1}\sum_{j=1}^{n}
\mathbb{E}_{\varepsilon}d_{M}(\pi_{k}(f(\varepsilon)),\pi_{k}(f(\varepsilon^{(j)})))^{2}.$$

The image of $f$ is finite, so it meets only finitely many of the pairwise disjoint sets $A_{k}$. For every other $k$, the map $\pi_{k}\circ f$ is constant. Summing over $k$ and using the definition of $I$, we obtain

$$\mathbb{E}_{\varepsilon}I(f(\varepsilon),f(\overline{\varepsilon}))
\le C^{2}n^{2/p-1}\sum_{j=1}^{n}
\mathbb{E}_{\varepsilon}I(f(\varepsilon),f(\varepsilon^{(j)})).$$

If $x,y\in A_{i}$, then $I(x,y)=d_{M}(x,y)^{2}$, so $V(x,y)=0$. Suppose now that $x\in A_{i}$ and $y\in A_{j}$ with $i\neq j$. Since $a_{i}\in A_{i}$ and $a_{j}\in A_{j}$, we have

$$\begin{aligned}
0\le I(x,y)
&=d_{M}(x,a_{i})^{2}+d_{M}(a_{j},y)^{2}\\
&\le \operatorname{diam}(A_{i})^{2}+\operatorname{diam}(A_{j})^{2}\\
&\le \delta^{2}(r_{i}^{2}+r_{j}^{2})\\
&\le 2\delta^{2}\max\{r_{i},r_{j}\}^{2}.
\end{aligned}$$

Moreover, squaring the distance bounds in the hypothesis gives

$$(1-\delta)^{2}\max\{r_{i},r_{j}\}^{2}
\le d_{M}(x,y)^{2}
\le(1+\delta)^{2}\max\{r_{i},r_{j}\}^{2}.$$

Consequently,

$$V(x,y)\ge ((1-\delta)^{2}-2\delta^{2})\max\{r_{i},r_{j}\}^{2}.$$

On the other hand, since $I(x,y)\ge 0$,

$$V(x,y)\le (1+\delta)^{2}\max\{r_{i},r_{j}\}^{2}.$$

Hence

$$((1-\delta)^{2}-2\delta^{2})\max\{r_{i},r_{j}\}^{2}
\le V(x,y)
\le (1+\delta)^{2}\max\{r_{i},r_{j}\}^{2},$$

whenever $x\in A_{i}$, $y\in A_{j}$ and $i\ne j$.

For the moment assume that $(1-\delta)^{2}-2\delta^{2}>0$, so that $V$ is nonnegative. We will choose $\delta_{p}$ at the end of the proof.

Fix $\varepsilon\in\{0,1\}^{n}$ and let $\varepsilon^{[j]}$ be obtained from $\varepsilon$ by flipping the first $j$ coordinates. Then $\varepsilon^{[0]}=\varepsilon$, $\varepsilon^{[n]}=\overline{\varepsilon}$ and

$$\varepsilon^{[j]}=(\varepsilon^{[j-1]})^{(j)},\qquad 1\le j\le n.$$

We claim that

$$V(f(\varepsilon),f(\overline{\varepsilon}))
\le \frac{(1+\delta)^{2}}{(1-\delta)^{2}-2\delta^{2}}
\sum_{j=1}^{n}V(f(\varepsilon^{[j-1]}),f(\varepsilon^{[j]})).$$

If $f(\varepsilon)$ and $f(\overline{\varepsilon})$ belong to the same set, then the left-hand side is zero and the right-hand side is nonnegative. Suppose that $f(\varepsilon)\in A_{i}$ and $f(\overline{\varepsilon})\in A_{j}$ with $i\ne j$. Choose $k\in\{i,j\}$ such that $r_{k}=\max\{r_{i},r_{j}\}$. By the upper bound for $V$,

$$V(f(\varepsilon),f(\overline{\varepsilon}))
\le (1+\delta)^{2}r_{k}^{2}.$$

Exactly one endpoint of the sequence $f(\varepsilon^{[0]}),\ldots,f(\varepsilon^{[n]})$ belongs to $A_{k}$. Thus there is a first $1\le m\le n$ at which membership in $A_{k}$ changes. One of the points $f(\varepsilon^{[m-1]})$ and $f(\varepsilon^{[m]})$ lies in $A_{k}$ and the other lies in some $A_{l}$ with $l\ne k$. By the lower bound for $V$,

$$\begin{aligned}
V(f(\varepsilon^{[m-1]}),f(\varepsilon^{[m]}))
&\ge ((1-\delta)^{2}-2\delta^{2})\max\{r_{l},r_{k}\}^{2}\\
&\ge ((1-\delta)^{2}-2\delta^{2})r_{k}^{2}.
\end{aligned}$$

Combining the two estimates and using the nonnegativity of $V$, we obtain

$$\begin{aligned}
V(f(\varepsilon),f(\overline{\varepsilon}))
&\le (1+\delta)^{2}r_{k}^{2}\\
&\le \frac{(1+\delta)^{2}}{(1-\delta)^{2}-2\delta^{2}}
V(f(\varepsilon^{[m-1]}),f(\varepsilon^{[m]}))\\
&\le \frac{(1+\delta)^{2}}{(1-\delta)^{2}-2\delta^{2}}
\sum_{j=1}^{n}V(f(\varepsilon^{[j-1]}),f(\varepsilon^{[j]})).
\end{aligned}$$

For each fixed $j$, the map $\varepsilon\mapsto\varepsilon^{[j-1]}$ is a bijection of the cube. Making the change of variables gives

$$\mathbb{E}_{\varepsilon}V(f(\varepsilon^{[j-1]}),f(\varepsilon^{[j]}))
=\mathbb{E}_{\varepsilon}V(f(\varepsilon),f(\varepsilon^{(j)})).$$

Thus, averaging over $\varepsilon$, we obtain

$$\mathbb{E}_{\varepsilon}V(f(\varepsilon),f(\overline{\varepsilon}))
\le \frac{(1+\delta)^{2}}{(1-\delta)^{2}-2\delta^{2}}
\sum_{j=1}^{n}\mathbb{E}_{\varepsilon}V(f(\varepsilon),f(\varepsilon^{(j)})).$$

Adding the two estimates and using $I(x,y)+V(x,y)=d_{M}(x,y)^{2}$, we obtain

$$\begin{aligned}
\mathbb{E}_{\varepsilon}d_{M}(f(\varepsilon),f(\overline{\varepsilon}))^{2}
&\le C^{2}n^{2/p-1}\sum_{j=1}^{n}
\mathbb{E}_{\varepsilon}I(f(\varepsilon),f(\varepsilon^{(j)}))\\
&\quad+\frac{(1+\delta)^{2}}{(1-\delta)^{2}-2\delta^{2}}
\sum_{j=1}^{n}\mathbb{E}_{\varepsilon}V(f(\varepsilon),f(\varepsilon^{(j)})).
\end{aligned}$$

By nonnegativity of $V$, to deduce \eqref{equation 4.2} it suffices to have

$$\frac{(1+\delta)^{2}}{(1-\delta)^{2}-2\delta^{2}}
\le C^{2}n^{2/p-1}.$$

Since $C\ge 1$, $n\ge 2$ and $2/p-1>0$, the right-hand side is at least $2^{2/p-1}$. It therefore suffices to require

$$(1-\delta)^{2}-2\delta^{2}>0,\quad\text{and}\quad
\frac{(1+\delta)^{2}}{(1-\delta)^{2}-2\delta^{2}}\le 2^{2/p-1}.$$

Since $(1-\delta)^{2}-2\delta^{2}=2-(1+\delta)^{2}$, these two conditions are equivalent to

$$2-(1+\delta)^{2}\ge 2^{1-2/p}(1+\delta)^{2},$$

or, equivalently,

$$(1+\delta)^{2}\le\frac{2}{1+2^{1-2/p}}.$$

As $1<p<2$, we may take

$$\delta_{p}=\sqrt{\frac{2}{1+2^{1-2/p}}}-1\in(0,1).$$

For every $0<\delta\le\delta_{p}$, both conditions hold. Consequently,

$$\begin{aligned}
\mathbb{E}_{\varepsilon}d_{M}(f(\varepsilon),f(\overline{\varepsilon}))^{2}
&\le C^{2}n^{2/p-1}\sum_{j=1}^{n}
\mathbb{E}_{\varepsilon}\bigl(I(f(\varepsilon),f(\varepsilon^{(j)}))
+V(f(\varepsilon),f(\varepsilon^{(j)}))\bigr)\\
&=C^{2}n^{2/p-1}\sum_{j=1}^{n}
\mathbb{E}_{\varepsilon}d_{M}(f(\varepsilon),f(\varepsilon^{(j)}))^{2}.
\end{aligned}$$

This proves \eqref{equation 4.2}. Since $n$ and $f$ were arbitrary, $\mathrm{BMW}_{p}(Y)\le C$.
\end{proof}

We can now characterize uniform cube embeddings and determine the optimal uniform distortion.

\begin{theorem}\label{theorem 4.9}
Let $M$ be a metric space and let $1<p<2$. Then

$$\sup_{n\ge1}c_{M}(Q_{p}^{n})
=\inf_{\substack{Y\subseteq M\\p_{Y}=p}}\mathrm{BMW}_{p}(Y),$$

where the infimum of the empty family is understood to be $\infty$. Moreover, if the supremum is finite, there exists a countable subset $Y\subseteq M$, closed in $M$ and having at most one accumulation point, such that $p_{Y}=p$ and

$$\mathrm{BMW}_{p}(Y)
=\sup_{n\ge1}c_{Y}(Q_{p}^{n})
=\sup_{n\ge1}c_{M}(Q_{p}^{n}).$$
\end{theorem}

\begin{proof}
Fix $Y\subseteq M$ with $p_{Y}=p$. Every bi-Lipschitz embedding into $Y$ is also a bi-Lipschitz embedding into $M$ with the same distortion. If $\mathrm{BMW}_{p}(Y)<\infty$, then $1<p_{Y}=p<2$ and Theorem~\ref{theorem 4.4} applies to $Y$. Hence

$$\sup_{n\ge1}c_{M}(Q_{p}^{n})
\le\sup_{n\ge1}c_{Y}(Q_{p}^{n})
\le\mathrm{BMW}_{p}(Y).$$

When $\mathrm{BMW}_{p}(Y)=\infty$, the second inequality holds in the extended real numbers and the first still follows from $Y\subseteq M$. Taking the infimum over all such $Y$, with the stated convention if there are none, gives

$$\sup_{n\ge1}c_{M}(Q_{p}^{n})
\le\inf_{\substack{Y\subseteq M\\p_{Y}=p}}\mathrm{BMW}_{p}(Y).$$

If $\sup_{n\ge 1}c_{M}(Q_{p}^{n})=\infty$, then both sides are infinite and the assertion follows. Suppose therefore that

$$C=\sup_{n\ge 1}c_{M}(Q_{p}^{n})<\infty.$$

It suffices to construct a countable subset $Y\subseteq M$, closed in $M$ and having at most one accumulation point, such that

$$p_{Y}=p\qquad\text{and}\qquad\mathrm{BMW}_{p}(Y)\le C.$$

Lemma~\ref{lemma 4.7} gives embeddings with distortion at most $C+\epsilon_{k}$. To obtain the exact bound $C$ in Lemma~\ref{lemma 4.8}, we use cubes with exponents slightly larger than $p$.

Let $(q_{k})_{k\ge 1}$ be a sequence in $(p,2)$ decreasing to $p$. Since $2^{1/p-1/q_{k}}>1$, for every $k\ge 1$ we may choose $\epsilon_{k}>0$ sufficiently small that

\begin{equation}\label{equation 4.3}
D_{k}=(C+\epsilon_{k})(1+\epsilon_{k})
<C2^{1/p-1/q_{k}}.
\end{equation}

By Lemma~\ref{lemma 4.5}, for every $k\ge 1$ there exist $m_{k}\in\mathbb{N}$ and a bi-Lipschitz embedding $F_{k}:Q_{q_{k}}^{k}\to Q_{p}^{m_{k}}$ with $F_{k}(0)=0$ and distortion at most $1+\epsilon_{k}$. Put

$$P_{k}=F_{k}(Q_{q_{k}}^{k})\subseteq Q_{p}^{m_{k}}.$$

Let $\delta_{p}$ be given by Lemma~\ref{lemma 4.8}. Fix $0<\delta\le\delta_{p}$ and apply Lemma~\ref{lemma 4.7} to the sets $P_{k}$ with parameters $\epsilon_{k}$ and $\delta$. We obtain pairwise disjoint finite sets $A_{k}\subseteq M$, positive numbers $r_{k}$ and bi-Lipschitz embeddings $G_{k}:P_{k}\to A_{k}$ onto $A_{k}$ with distortion at most $C+\epsilon_{k}$. Moreover,

$$\operatorname{diam}(A_{k})\le \delta r_{k},\quad k\ge 1,$$

and

$$(1-\delta)\max\{r_{i},r_{j}\}\le d_{M}(x,y)
\le(1+\delta)\max\{r_{i},r_{j}\}$$

for every $i\ne j$, $x\in A_{i}$ and $y\in A_{j}$.

Let $Y$ be the union of the sets $A_{k}$, together with the additional point $z$ if required by Lemma~\ref{lemma 4.7}. In that case put $A_{0}=\{z\}$ and $r_{0}=0$. The preceding estimates remain valid with this additional set. In either case, $Y$ is countable, closed in $M$ and has at most one accumulation point.

For each $k\ge 1$, the composition

$$T_{k}=G_{k}\circ F_{k}:Q_{q_{k}}^{k}\to A_{k}$$

is a bijection with distortion at most $D_{k}$, where $D_{k}$ is given by \eqref{equation 4.3}. Thus there is an $s_{k}>0$ such that

$$s_{k}\|u-v\|_{q_{k}}
\le d_{M}(T_{k}(u),T_{k}(v))
\le D_{k}s_{k}\|u-v\|_{q_{k}}$$

for every $u,v\in Q_{q_{k}}^{k}$.

We claim that $\mathrm{BMW}_{p}(A_{k})\le C$ for every $k\ge 1$. Fix $k\ge 1$. Let $m\ge 1$ and $g:\{0,1\}^{m}\to Q_{q_{k}}^{k}$. As before, let $\varepsilon^{[j]}$ be obtained from $\varepsilon$ by flipping its first $j$ coordinates. Since $\|u-v\|_{q_{k}}^{q_{k}}=\|u-v\|_{1}$ on $\{0,1\}^{k}$, the triangle inequality in $\ell_{1}$ followed by H\"{o}lder's inequality gives

$$\begin{aligned}
\|g(\varepsilon)-g(\overline{\varepsilon})\|_{q_{k}}^{2}
&\le \left(\sum_{j=1}^{m}
\|g(\varepsilon^{[j-1]})-g(\varepsilon^{[j]})\|_{q_{k}}^{q_{k}}\right)^{2/q_{k}}\\
&\le m^{2/q_{k}-1}\sum_{j=1}^{m}
\|g(\varepsilon^{[j-1]})-g(\varepsilon^{[j]})\|_{q_{k}}^{2}.
\end{aligned}$$

Since $\varepsilon^{[j-1]}$ is uniformly distributed and $\varepsilon^{[j]}=(\varepsilon^{[j-1]})^{(j)}$, averaging over $\varepsilon$ gives

$$\mathbb{E}_{\varepsilon}\|g(\varepsilon)-g(\overline{\varepsilon})\|_{q_{k}}^{2}
\le m^{2/q_{k}-1}\sum_{j=1}^{m}
\mathbb{E}_{\varepsilon}\|g(\varepsilon)-g(\varepsilon^{(j)})\|_{q_{k}}^{2}.$$

Now let $f:\{0,1\}^{m}\to A_{k}$. Since $T_{k}$ is a bijection, we may apply the preceding inequality to $g=T_{k}^{-1}\circ f$. Using the upper and lower bounds for $T_{k}$, we obtain

$$\begin{aligned}
\mathbb{E}_{\varepsilon}d_{M}(f(\varepsilon),f(\overline{\varepsilon}))^{2}
&\le D_{k}^{2}s_{k}^{2}\mathbb{E}_{\varepsilon}
\|g(\varepsilon)-g(\overline{\varepsilon})\|_{q_{k}}^{2}\\
&\le D_{k}^{2}s_{k}^{2}m^{2/q_{k}-1}
\sum_{j=1}^{m}\mathbb{E}_{\varepsilon}
\|g(\varepsilon)-g(\varepsilon^{(j)})\|_{q_{k}}^{2}\\
&\le D_{k}^{2}m^{2/q_{k}-1}
\sum_{j=1}^{m}\mathbb{E}_{\varepsilon}
d_{M}(f(\varepsilon),f(\varepsilon^{(j)}))^{2}.
\end{aligned}$$

Thus $\mathrm{BMW}_{q_{k}}^{m}(A_{k})\le D_{k}$.

For fixed $m$, the exponent in the BMW inequality enters only through the power of $m$ multiplying the sum over the edges. Comparing the optimal constants gives

$$\mathrm{BMW}_{p}^{m}(A_{k})
=m^{1/q_{k}-1/p}\mathrm{BMW}_{q_{k}}^{m}(A_{k}).$$

Since $1/q_{k}-1/p<0$, for $m\ge 2$ it follows from \eqref{equation 4.3} that

$$\mathrm{BMW}_{p}^{m}(A_{k})
\le 2^{1/q_{k}-1/p}D_{k}<C.$$

For $m=1$, the diagonal is the unique edge, so $\mathrm{BMW}_{p}^{1}(A_{k})=1\le C$. Taking the supremum over $m$ gives $\mathrm{BMW}_{p}(A_{k})\le C$ for every $k\ge 1$.

If the singleton $A_{0}$ is present, it satisfies the same bound trivially. Including it in the enumeration of the sets if necessary, we may apply Lemma~\ref{lemma 4.8} with the chosen $\delta$ to obtain

$$\mathrm{BMW}_{p}(Y)\le C.$$

In particular, $p_{Y}\ge p$.

To prove the reverse inequality, fix $p<q\le 2$ and suppose that $Y$ has BMW type $q$ with constant $B<\infty$. Since $\|\varepsilon-\overline{\varepsilon}\|_{q_{k}}=k^{1/q_{k}}$ and $\|\varepsilon-\varepsilon^{(j)}\|_{q_{k}}=1$, applying the BMW inequality to $T_{k}:\{0,1\}^{k}\to Y$ and using the distortion bounds gives

$$\begin{aligned}
s_{k}^{2}k^{2/q_{k}}
&\le \mathbb{E}_{\varepsilon}
d_{M}(T_{k}(\varepsilon),T_{k}(\overline{\varepsilon}))^{2}\\
&\le B^{2}k^{2/q-1}\sum_{j=1}^{k}
\mathbb{E}_{\varepsilon}
d_{M}(T_{k}(\varepsilon),T_{k}(\varepsilon^{(j)}))^{2}\\
&\le B^{2}D_{k}^{2}s_{k}^{2}k^{2/q}.
\end{aligned}$$

Since $s_{k}>0$ and $D_{k}<C2^{1/p-1/q_{k}}<2C$, we obtain

$$B\ge \frac{k^{1/q_{k}-1/q}}{D_{k}}
\ge \frac{k^{1/q_{k}-1/q}}{2C}.$$

Since $1/q_{k}-1/q\to 1/p-1/q>0$, for all sufficiently large $k$ we have

$$\frac{1}{q_{k}}-\frac{1}{q}
\ge\frac{1}{2}\left(\frac{1}{p}-\frac{1}{q}\right)>0.$$

Hence the lower bound for $B$ tends to infinity, a contradiction. It follows that $p_{Y}=p$. Applying the inequalities at the beginning of the proof to this $Y$ gives

$$C\le\sup_{n\ge1}c_{Y}(Q_{p}^{n})
\le\mathrm{BMW}_{p}(Y)\le C.$$

Thus equality holds throughout and the infimum is attained by $Y$.
\end{proof}

Taking $p=p_{M}$ in Theorem~\ref{theorem 4.9}, we obtain the following characterization of metric spaces for which the metric Maurey--Pisier problem has an affirmative answer.

\begin{corollary}\label{corollary 4.10}
Let $M$ be a metric space such that $1<p_{M}<2$. Then

$$\sup_{n\ge 1}c_{M}(Q_{p_{M}}^{n})<\infty$$

if and only if there exists a countable subset $Y\subseteq M$, closed in $M$ and having at most one accumulation point, such that

$$p_{Y}=p_{M}\qquad\text{and}\qquad
\mathrm{BMW}_{p_{Y}}(Y)<\infty.$$
\end{corollary}

\section{Almost isometric cube embeddings into finite \texorpdfstring{$\ell_{2}$}{l2} products}\label{section 5}

Naor \cite[Theorem~1.15]{NaorSpectral} proved that for every metric space $M$ with at least two points and every $n\ge 1$, there exists $N=N(n,M)\ge 1$ such that

$$c_{\ell_{2}^{N}(M)}(Q_{p_{M}}^{n})\le \mathrm{BMW}_{p_{M}}(M)^{2}.$$

Here $\ell_{2}^{N}(M)$ denotes $M^{N}$ equipped with the metric

$$d_{\ell_{2}^{N}(M)}(x,y)=\left(\sum_{i=1}^{N}d_{M}(x_{i},y_{i})^{2}\right)^{1/2}.$$

Thus, whenever $\mathrm{BMW}_{p_{M}}(M)<\infty$, the cubes $Q_{p_{M}}^{n}$ embed with uniformly bounded distortion into finite $\ell_{2}$ products of $M$.

This led Naor \cite[Section~1.3.2]{NaorSpectral} to ask whether, for every metric space $M$ and every $1<p<2$, the following implication holds.

\begin{equation}\label{equation 5.1}
\sup_{n\ge 1}\inf_{N\ge 1}c_{\ell_{2}^{N}(M)}(Q_{p}^{n})<\infty
\quad\Longrightarrow\quad
\sup_{n\ge 1}c_{M}(Q_{p}^{n})<\infty.
\end{equation}

In other words, if the cubes $Q_{p}^{n}$ embed with uniformly bounded distortion into finite $\ell_{2}$ products of $M$, must they also embed with uniformly bounded distortion into $M$ itself? Here the number of factors $N$ may depend on $n$, whereas the distortion bound is independent of $n$.

Suppose that $1<p_{M}<2$ and $\mathrm{BMW}_{p_{M}}(M)<\infty$. By Naor's theorem, the hypothesis of \eqref{equation 5.1} holds for $p=p_{M}$. The conclusion is precisely the assertion of the metric Maurey--Pisier problem for $M$. In this case, Theorem~\ref{theorem 4.4} gives the quantitative bound

$$\sup_{n\ge 1}c_{M}(Q_{p_{M}}^{n})\le \mathrm{BMW}_{p_{M}}(M).$$

We show that for every $1<p<2$, the implication \eqref{equation 5.1} fails for some metric space $M$ satisfying $p_{M}=p$. Recall that, by Theorems~\ref{theorem 3.4} and~\ref{theorem 3.5}, the metric space $M_{p}$ constructed in Section~\ref{section 3} satisfies

$$p_{M_{p}}=p,\qquad \mathrm{BMW}_{p}(M_{p})=\infty,\qquad
\lim_{n\to\infty}c_{M_{p}}(Q_{p}^{n})=\infty.$$

Nevertheless, the same cubes admit almost isometric embeddings into finite $\ell_{2}$ products of $M_{p}$.

\begin{theorem}\label{theorem 5.1}
Let $1<p<2$. Then, for every $n\ge 1$,

$$\inf_{N\ge 1}c_{\ell_{2}^{N}(M_{p})}(Q_{p}^{n})=1.$$
\end{theorem}

Equivalently, for every $n\ge 1$ and every $\epsilon>0$, there exist $N\ge 1$ and a bi-Lipschitz embedding of $Q_{p}^{n}$ into $\ell_{2}^{N}(M_{p})$ with distortion at most $1+\epsilon$.

\begin{proof}
Fix $1<p<2$ and $n\ge 1$. Recall that $M_{p}$ is $\ell_{1}$ equipped with the metric

$$d_{p}(x,y)=\varphi_{p}(\|x-y\|_{1}),\qquad
\varphi_{p}(t)=t^{1/p}2^{(1-1/p)H(\log_{2}t)},\quad t>0,$$

where $\varphi_{p}(0)=0$ and

$$H(u)=\sum_{i=1}^{\infty}4^{i}\tau(16^{-i}u),\qquad
\tau(u)=\inf_{k\in\mathbb{Z}}|u-2k|.$$

Identify $x\in\{0,1\}^{n}$ with $(x_{1},\ldots,x_{n},0,\ldots)\in\ell_{1}$. For distinct $x,y\in Q_{p}^{n}$, put $k=\|x-y\|_{1}$. Then

$$\|x-y\|_{p}=k^{1/p}\quad\text{and}\quad
d_{p}(2^{u}x,2^{u}y)=\varphi_{p}(2^{u}k).$$

Choose an integer $j\ge 1$ such that $\log_{2}n\le 14\cdot 16^{j}$ and put

$$H_{j}(u)=\sum_{i=1}^{j}4^{i}\tau(16^{-i}u).$$

Notice that $H_{j}$ is $2\cdot 16^{j}$-periodic. Indeed, since $\tau$ is $2$-periodic, for every $1\le i\le j$ we have

$$\tau(16^{-i}(u+2\cdot 16^{j}))
=\tau(16^{-i}u+2\cdot 16^{j-i})=\tau(16^{-i}u).$$

For $0\le u\le 2\cdot 16^{j}+\log_{2}n$, our choice of $j$ gives

$$u\le 2\cdot 16^{j}+14\cdot 16^{j}=16^{j+1}.$$

Consequently, $0\le 16^{-i}u\le 1$ whenever $i>j$. Since $\tau(t)=t$ for $0\le t\le 1$, it follows that

$$H(u)-H_{j}(u)=\sum_{i=j+1}^{\infty}4^{i}\tau(16^{-i}u)
=u\sum_{i=j+1}^{\infty}4^{-i}=\frac{u}{3\cdot 4^{j}}.$$

Define $q=q(j)$ by

$$\frac{1}{q}=\frac{1}{p}+\frac{1-1/p}{3\cdot 4^{j}}.$$

Since $1/p<1/q<1$, we have $1<q<p$. Moreover, $q\to p$ as $j\to\infty$. For $0\le u\le 2\cdot 16^{j}+\log_{2}n$, we obtain

$$\varphi_{p}(2^{u})
=2^{u/p}2^{(1-1/p)\left(H_{j}(u)+\frac{u}{3\cdot 4^{j}}\right)}
=2^{u/q}2^{(1-1/p)H_{j}(u)}.$$

For every $1\le k\le n$ and $0\le u\le 2\cdot 16^{j}$, applying this identity at $u+\log_{2}k$ gives

$$\varphi_{p}(2^{u}k)=(2^{u}k)^{1/q}2^{(1-1/p)H_{j}(u+\log_{2}k)}.$$

Squaring both sides and multiplying by $2^{-2u/q}$, we obtain

$$2^{-2u/q}\varphi_{p}(2^{u}k)^{2}
=k^{2/q}2^{2(1-1/p)H_{j}(u+\log_{2}k)}.$$

Making the change of variables $v=u+\log_{2}k$ and using the fact that the integral of a periodic function over a full period is independent of the initial point, we obtain

$$\begin{aligned}
\int_{0}^{2\cdot 16^{j}}2^{-2u/q}\varphi_{p}(2^{u}k)^{2}\,du
&=k^{2/q}\int_{\log_{2}k}^{2\cdot 16^{j}+\log_{2}k}
2^{2(1-1/p)H_{j}(v)}\,dv\\
&=k^{2/q}\int_{0}^{2\cdot 16^{j}}2^{2(1-1/p)H_{j}(v)}\,dv\\
&=Ck^{2/q},
\end{aligned}$$

where $C>0$ depends only on $p$ and $j$.

Fix $0<\epsilon<1$. Since the integrands are continuous and there are only finitely many values of $k$, we may choose $m\ge 1$ sufficiently large so that, setting

$$u_{i}=\frac{2i\cdot 16^{j}}{m},\quad 1\le i\le m,$$

the corresponding Riemann sums satisfy

$$\left|\frac{2\cdot 16^{j}}{m}\sum_{i=1}^{m}
2^{-2u_{i}/q}\varphi_{p}(2^{u_{i}}k)^{2}-Ck^{2/q}\right|
<\epsilon Ck^{2/q}$$

for every $1\le k\le n$.

Notice that for each $1\le k\le n$, the function

$$(t_{1},\ldots,t_{m})\mapsto
\sum_{i=1}^{m}t_{i}\varphi_{p}(2^{u_{i}}k)^{2}$$

is continuous. Since the preceding inequalities are strict and there are only finitely many of them, they remain valid if we replace each coefficient

$$\frac{2\cdot 16^{j}}{m}2^{-2u_{i}/q}$$

by a sufficiently close positive rational number. By the density of $\mathbb{Q}$ in $\mathbb{R}$ and taking a common denominator, we obtain positive integers $a_{1},\ldots,a_{m},A$ such that

\begin{equation}\label{equation 5.2}
\left|\sum_{i=1}^{m}\frac{a_{i}}{A}
\varphi_{p}(2^{u_{i}}k)^{2}-Ck^{2/q}\right|
<\epsilon Ck^{2/q}
\end{equation}

for every $1\le k\le n$.

Put $N=\sum_{i=1}^{m}a_{i}$ and define $F:Q_{p}^{n}\to\ell_{2}^{N}(M_{p})$ by

$$F(x)=\left(\underbrace{2^{u_{1}}x,\ldots,2^{u_{1}}x}_{a_{1}\text{ times}},
\ldots,\underbrace{2^{u_{m}}x,\ldots,2^{u_{m}}x}_{a_{m}\text{ times}}\right).$$

For every distinct $x,y\in Q_{p}^{n}$ with $k=\|x-y\|_{1}$, we have

$$\begin{aligned}
\frac{1}{A}d_{\ell_{2}^{N}(M_{p})}(F(x),F(y))^{2}
&=\sum_{i=1}^{m}\frac{a_{i}}{A}d_{p}(2^{u_{i}}x,2^{u_{i}}y)^{2}\\
&=\sum_{i=1}^{m}\frac{a_{i}}{A}\varphi_{p}(2^{u_{i}}k)^{2}.
\end{aligned}$$

Consequently, by \eqref{equation 5.2},

$$\sqrt{(1-\epsilon)AC}k^{1/q}
\le d_{\ell_{2}^{N}(M_{p})}(F(x),F(y))
\le\sqrt{(1+\epsilon)AC}k^{1/q}.$$

Since $q<p$ and $1\le k\le n$, we have

$$\|x-y\|_{p}=k^{1/p}\le k^{1/q}
\le n^{1/q-1/p}\|x-y\|_{p}.$$

Thus, setting $s=\sqrt{(1-\epsilon)AC}$, we obtain

$$s\|x-y\|_{p}\le d_{\ell_{2}^{N}(M_{p})}(F(x),F(y))
\le\sqrt{\frac{1+\epsilon}{1-\epsilon}}
n^{1/q-1/p}s\|x-y\|_{p}.$$

Hence, by the definition of distortion,

$$\begin{aligned}
1\le\inf_{L\ge 1}c_{\ell_{2}^{L}(M_{p})}(Q_{p}^{n})
&\le c_{\ell_{2}^{N}(M_{p})}(Q_{p}^{n})\\
&\le\sqrt{\frac{1+\epsilon}{1-\epsilon}}n^{1/q-1/p}\\
&=\sqrt{\frac{1+\epsilon}{1-\epsilon}}
n^{\frac{1-1/p}{3\cdot 4^{j}}}.
\end{aligned}$$

For fixed $j$, the infimum on the left is independent of $\epsilon$. Letting $\epsilon\to 0$, we obtain

$$1\le\inf_{L\ge 1}c_{\ell_{2}^{L}(M_{p})}(Q_{p}^{n})
\le n^{\frac{1-1/p}{3\cdot 4^{j}}}.$$

Since $n$ is fixed and the preceding inequality holds for every sufficiently large $j$, letting $j\to\infty$ gives

$$\inf_{L\ge 1}c_{\ell_{2}^{L}(M_{p})}(Q_{p}^{n})=1.$$

This completes the proof.
\end{proof}

Combining Theorems~\ref{theorem 3.5} and~\ref{theorem 5.1}, we obtain

$$\sup_{n\ge 1}\inf_{N\ge 1}c_{\ell_{2}^{N}(M_{p})}(Q_{p}^{n})=1
\qquad\text{and}\qquad
\lim_{n\to\infty}c_{M_{p}}(Q_{p}^{n})=\infty.$$

This gives a negative answer to Naor's question for every $1<p<2$.

\section*{Acknowledgments}
P.I.~acknowledges partial support from US National Science Foundation grant DMS-2554183, a Humboldt Research Fellowship for Experienced Researchers and the Simons Foundation International grant SFI-MPS-SFM-00010518. The authors acknowledge the use of AI tools in the preparation of this manuscript.


\begin{thebibliography}{99}

\bibitem{BLM}
S.~Boucheron, G.~Lugosi, and P.~Massart,
\emph{Concentration Inequalities: A Nonasymptotic Theory of Independence},
Oxford University Press, Oxford, 2013.
\href{https://doi.org/10.1093/acprof:oso/9780199535255.001.0001}
{doi:10.1093/acprof:oso/9780199535255.001.0001}.

\bibitem{BMW}
J.~Bourgain, V.~Milman, and H.~Wolfson,
\emph{On type of metric spaces},
Trans. Amer. Math. Soc. \textbf{294} (1986), no.~1, 295--317.
\href{https://doi.org/10.1090/S0002-9947-1986-0819949-8}
{doi:10.1090/S0002-9947-1986-0819949-8}.

\bibitem{Diestel}
R.~Diestel,
\emph{Graph Theory}, 5th ed.,
Graduate Texts in Mathematics, vol.~173,
Springer, Berlin, 2017.
\href{https://doi.org/10.1007/978-3-662-53622-3}
{doi:10.1007/978-3-662-53622-3}.

\bibitem{Dobos}
J.~Dobo\v{s},
\emph{A survey of metric preserving functions},
Questions Answers Gen. Topology \textbf{13} (1995), 129--134.

\bibitem{Dvoretzky}
A.~Dvoretzky,
\emph{Some results on convex bodies and Banach spaces},
in \emph{Proceedings of the International Symposium on Linear Spaces
(Jerusalem, 1960)}, Jerusalem Academic Press, Jerusalem, 1961,
123--160.

\bibitem{Enflo}
P.~Enflo,
\emph{On the nonexistence of uniform homeomorphisms between $L_p$-spaces},
Ark. Mat. \textbf{8} (1969), 103--105.
\href{https://doi.org/10.1007/BF02589549}
{doi:10.1007/BF02589549}.

\bibitem{Enflo1978}
P.~Enflo,
\emph{On infinite-dimensional topological groups},
S\'eminaire Maurey--Schwartz (1977--1978),
Expos\'es nos.~10--11, 11~pp.

\bibitem{HeinrichHinrichs}
S.~Heinrich and A.~Hinrichs,
\emph{On the randomized complexity of Banach space valued integration},
Studia Math. \textbf{223} (2014), no.~3, 205--215.
\href{https://doi.org/10.4064/sm223-3-2}
{doi:10.4064/sm223-3-2}.

\bibitem{IVV}
P.~Ivanisvili, R.~van Handel, and A.~Volberg,
\emph{Rademacher type and Enflo type coincide},
Ann. of Math. (2) \textbf{192} (2020), no.~2, 665--678.
\href{https://doi.org/10.4007/annals.2020.192.2.8}
{doi:10.4007/annals.2020.192.2.8}.

\bibitem{Li}
S.~Li,
\emph{Enflo type, Hamming cubes and edge Markov type},
preprint (2026),
\href{https://hexagonmath.org/2612.04590v1}
{Hexagon:2612.04590}.

\bibitem{MaureyPisier}
B.~Maurey and G.~Pisier,
\emph{S\'eries de variables al\'eatoires vectorielles ind\'ependantes
et propri\'et\'es g\'eom\'etriques des espaces de Banach},
Studia Math. \textbf{58} (1976), no.~1, 45--90.
\href{https://doi.org/10.4064/sm-58-1-45-90}
{doi:10.4064/sm-58-1-45-90}.

\bibitem{NaorSpectral}
A.~Naor,
\emph{Comparison of metric spectral gaps},
Anal. Geom. Metr. Spaces \textbf{2} (2014), no.~1, 1--52.
\href{https://doi.org/10.2478/agms-2014-0001}
{doi:10.2478/agms-2014-0001}.

\bibitem{Pisier1973}
G.~Pisier,
\emph{Sur les espaces de Banach qui ne contiennent pas
uniform\'ement de $\ell_1^n$},
C. R. Acad. Sci. Paris S\'er. A--B \textbf{277} (1973), A991--A994.

\bibitem{Pisier}
G.~Pisier,
\emph{Probabilistic methods in the geometry of Banach spaces},
in \emph{Probability and Analysis (Varenna, 1985)},
Lecture Notes in Math., vol.~1206,
Springer-Verlag, Berlin, 1986, 167--241.
\href{https://doi.org/10.1007/BFb0076302}
{doi:10.1007/BFb0076302}.

\bibitem{Tzafriri}
L.~Tzafriri,
\emph{On the type and cotype of Banach spaces},
Israel J. Math. \textbf{32} (1979), no.~1, 32--38.
\href{https://doi.org/10.1007/BF02761182}
{doi:10.1007/BF02761182}.

\end{thebibliography}
\end{document}